\documentclass[12pt]{amsart}

\usepackage{mathrsfs}
\usepackage{amsmath}
\usepackage{amssymb}
\usepackage{amsfonts}
\usepackage{amsthm}
\usepackage{mathtools}
\usepackage{enumitem}
\usepackage{hyperref}
\usepackage[nameinlink,capitalise]{cleveref}
\usepackage{color}
\numberwithin{equation}{section}

\theoremstyle{plain}
\newtheorem{theorem}{Theorem}[section]
\newtheorem{proposition}[theorem]{Proposition}
\newtheorem{lemma}[theorem]{Lemma}
\newtheorem{corollary}[theorem]{Corollary}

\theoremstyle{definition}
\newtheorem{definition}[theorem]{Definition}
\newtheorem{example}[theorem]{Example}
\theoremstyle{remark}
\newtheorem{remark}[theorem]{Remark}

\newcommand{\kk}{k}
\newcommand{\mm}{\mathfrak m}
\renewcommand{\aa}{\mathfrak a}
\newcommand{\pp}{\mathfrak p}
\newcommand{\qq}{\mathfrak q}
\newcommand{\nn}{\mathfrak n}
\newcommand{\RR}{\mathcal R}
\newcommand{\FF}{\mathcal F}
\newcommand{\II}{\mathcal I}
\newcommand{\CSoc}{\mathscr S}
\newcommand{\Soc}{\operatorname{Soc}}
\newcommand{\Ext}{\operatorname{Ext}}
\newcommand{\Hom}{\operatorname{Hom}}
\newcommand{\depth}{\operatorname{depth}}
\newcommand{\grade}{\operatorname{grade}}
\newcommand{\htop}{\operatorname{ht}}
\newcommand{\Spec}{\operatorname{Spec}}
\newcommand{\Frac}{\operatorname{Frac}}
\newcommand{\indeg}{\operatorname{indeg}}
\newcommand{\dstab}{\operatorname{dstab}}
\newcommand{\pd}{\operatorname{pd}}
\newcommand{\Tor}{\operatorname{Tor}}

\title{Stabilization at Minimum Depth for Noetherian Graded Families of Ideals}

\author[Zexin Wang]{Zexin Wang}
\address{Zexin Wang, School of Mathematical Sciences, Soochow University, Suzhou 215006, P.R. China}
\email{zexinwang6@outlook.com}
\author[Dancheng Lu]{Dancheng Lu}
\address{Dancheng Lu, School of Mathematical Sciences, Soochow University, Suzhou 215006, P.R. China}
\email{ludancheng@suda.edu.cn}
\author[Hong Wang]{Hong Wang$^{*}$}
\address{Hong Wang, School of Mathematics and Statistics, Suzhou University of Technology, Changshu 215500, P.R. China}
\email{wanghong@szut.edu.cn}
\thanks{$*$ Corresponding author.}

\begin{document}

\begin{abstract}
Let \(\mathcal I=\{I_t\}_{t\ge0}\) be a Noetherian graded family of homogeneous ideals in a polynomial ring. We study stabilization of its depth function at the minimum value and persistence from the first attainment of this minimum.

We construct a finitely generated graded module over the special fiber ring of \(\mathcal I\), called the critical module, whose nonzero graded components occur precisely at the indices where the minimum depth is attained. Under a compatible multigrading, its multigraded Hilbert function also determines the multigraded Betti numbers in homological degree \(p=\max_{t\ge0}\operatorname{pd} I_t\), which we call the critical multigraded Betti numbers. In terms of the associated primes of this module, we establish sufficient conditions for eventual stabilization at the minimum and for persistence from its first attainment. In particular, if the Rees algebra of \(\mathcal I\) is Cohen--Macaulay and its special fiber ring is a domain, then the depth function remains constant once it attains its minimum. As a consequence of these criteria, we show that the depth function of the integral closures of powers of any nonzero proper monomial ideal remains constant once it attains its minimum.

For ordinary powers of binomial edge ideals of complete multipartite graphs with at least three parts, we explicitly describe the critical module, up to a grading shift, as a graded fractional ideal of the special fiber ring. This yields the complete depth function and formulas for the critical multigraded Betti numbers.
\end{abstract}
\maketitle

\section{Introduction}
\label{sec:introduction}

Let $S=\kk[x_1,\ldots,x_n]$ be a polynomial ring over a field $\kk$,
with homogeneous maximal ideal $\mm=(x_1,\ldots,x_n)$.
A family $\II=\{I_t\}_{t\ge0}$ of homogeneous ideals in $S$
is called a {\it graded family} if $I_0=S$ and
$I_uI_v\subseteq I_{u+v}$ for all $u,v\ge0$.
The family $\II$ is called {\it Noetherian} if its Rees algebra
$\RR=\RR(\II):=\bigoplus_{t\ge0}I_tT^t$ is Noetherian.
Throughout the paper, we consider Noetherian graded families
satisfying $0\ne I_t\subsetneq S$ for all $t\ge1$.
Our aim is to investigate the minimum value of the depth function
$t\mapsto\depth I_t$, whether it eventually stabilizes at
this minimum, whether the minimum depth persists from the first index
at which it is attained, and how to determine the stabilization index
when such stabilization occurs.

Questions of this kind have been studied extensively for ordinary powers of ideals and, more generally, for Noetherian filtrations. Although much of this work is formulated in terms of quotient rings, the corresponding depth questions are equivalent, since  every nonzero proper homogeneous ideal $I\subset S$ satisfies $\depth I=\depth(S/I)+1$. For an ideal $J$ in a Noetherian local ring $R$, Burch's inequality states that $\ell(J)\leq \dim R-\inf_{t\ge1}\depth(R/J^t)$, where $\ell(J)$ is the analytic spread of $J$, namely the dimension
of its special fiber ring (also called the fiber cone), see \cite[Corollary, p. 373]{BurchAnalyticSpread}. In \cite{BrodmannAnalyticSpread},  Brodmann strengthened this inequality by replacing the infimum with the eventual value of $\depth(R/J^t)$.
Eisenbud and Huneke  in \cite[Proposition~3.3]{EisenbudHuneke} showed that, if $J$ has positive height and its
associated graded ring is Cohen--Macaulay, then equality holds
in Burch's inequality and the minimum depth persists from the first
index at which it is attained. Moreover, Kinoshita et al. established
Burch's inequality for Noetherian descending filtrations
over local rings, showing that equality holds when the associated
graded ring is Cohen--Macaulay, see
\cite[Theorem 1.1]{KinoshitaEtAlBurchFiltrations}.
For further work on depth functions
and related questions for filtrations, see, for example,
\cite{DichiSangareFiltrations,HaNguyenTrungTrungDepthFunctions,
    HerzogHibiDepthPowers,LamNgoTrungDepthIndex,
    NamVarbaroEarlyDepth}
and the references therein.

Unlike descending filtrations, graded families need not satisfy
$I_{t+1}\subseteq I_t$. Thus the usual associated graded ring
$\bigoplus_{t\ge0}I_t/I_{t+1}$ may not be well-defined, whereas
the Rees algebra $\RR$ and the special fiber ring
$\FF=\FF(\II):=\RR/\mm\RR$ are always defined.
When $\RR$ is Noetherian, it is a finitely generated
$S$-algebra, and $\FF$ is a finitely generated $\kk$-algebra.
Moreover, the depth function is eventually periodic
(see Section \ref{sec:setup}), but need not be eventually
constant.  Herzog, Hibi and Trung  proved that the symbolic Rees algebra of every monomial ideal is Noetherian (see \cite{HerzogHibiTrungVertexCover}), while Nguyen and Trung
constructed monomial ideals whose symbolic power depth functions
are not eventually constant (see \cite{NguyenTrungSymbolicDepth}).
Thus, Noetherianity alone neither guarantees the eventual stabilization
of the depth function nor its stabilization at the minimum.
For other studies on graded families of ideals, see, for example,
\cite{CidRuizMontanoMixed,CidRuizMontanoGradedFamilies,
    CutkoskyGradedFamilies,HaNguyenNguyenAsymptoticRegularity}
and the references therein.

In this paper, we set $\aa=\mm\RR$.
For every $i,t\ge0$, there is a natural isomorphism
$\bigl(H^i_{\aa}(\RR)\bigr)_t\cong H^i_{\mm}(I_t)$.
This isomorphism provides a natural framework for studying
the local cohomology modules of all the ideals $I_t$
simultaneously.
For an ideal $I$ in a Noetherian local ring, or a homogeneous
ideal in a standard graded algebra over a field,
Chu, Herzog and Lu in \cite[Proposition 1]{ChuHerzogLu} introduced the socle module
$\operatorname{Soc}(I)=\bigoplus_{t\ge0}(I^t:\mm)/I^t$
and proved that it is a finitely generated graded module
over the corresponding special fiber ring.
We extend their construction to the Noetherian graded
family $\II$ by defining its \emph{cohomological socle modules}\\[-0.3cm]
\[
\CSoc^i(\II)=\bigoplus_{t\ge0}\Soc H^i_{\mm}(I_t)
\quad \text{for all} \quad i\ge0.
\]\\[-0.3cm]
The multiplication maps make each $\CSoc^i(\II)$ a graded
$\FF$-module (see Subsection~\ref{subsection3.1}).
For the ordinary power family $\II'=\{I^t\}_{t\ge0}$
with $n\ge2$, $\CSoc^1(\II')$ is naturally isomorphic
to $\operatorname{Soc}(I)$ as a graded $\FF(\II')$-module
(see Remark~\ref{rem:Chu--Herzog--Lu}).
Since $H^i_{\mm}(I_t)$ is nonzero if and only if its socle
is nonzero, the Hilbert functions of these cohomological socle
modules collectively determine the entire depth function.

Put $c=\grade_{\RR}(\aa,\RR)$ and $p=n-c$.
We prove that $\CSoc^i(\II)=0$ for all $i<c$, so that
$\CSoc^c(\II)$ is the first cohomological socle module
that can be nonzero. We call $\CSoc^c(\II)$ the
\emph{critical cohomological socle module} and $c$ the
\emph{critical depth} of $\II$. We further prove that
$\CSoc^c(\II)\ne0$ and that
$c=\min_{t\ge1}\depth I_t$
(see Theorem \ref{thm:critical-grade} and
Corollary \ref{cor:critical-depth}).
For each $t\ge0$, we call the Betti numbers of $I_t$
in homological degree $p$ its \emph{critical Betti numbers}. Put $M_c=\Ext^c_{\RR}(\FF,\RR)$ and call it the \emph{critical module} of $\II$.
Our first main result is as follows.

\begin{trivlist}
\item\relax
\textbf{Theorem A
(Theorem~\ref{thm:critical-grade} and
Corollaries~\ref{cor:critical-depth}
and~\ref{cor:critical-betti-row}).}
\itshape
There is a natural graded $\FF$-module isomorphism
\[
M_c\cong\CSoc^c(\II),
\]
where $M_c$ is nonzero and finitely generated over $\FF$. Moreover,
\[
c=\min_{t\ge1}\depth I_t
\]
and for all $t\geq 0$, $\depth I_t=c$ if and only if $(M_c)_t\ne0$.
If $S$ is $\mathbb Z^m$-graded with homogeneous variables and
every $I_t$ is homogeneous for this grading, put
$\omega=\sum_{i=1}^n\deg_{\mathbb Z^m}x_i$.
Then, for all $t\ge0$ and $\gamma\in\mathbb Z^m$,
\[
\beta_{p,\gamma}(I_t)
=\dim_{\kk}(M_c)_{t,\gamma-\omega}.
\]
\end{trivlist}

Let $\dstab(\II)$ denote the \emph{index of depth stability},
defined as the least integer $N\ge1$ such that
$\depth I_t=\depth I_N$ for all $t\ge N$;  with
$\dstab(\II)=+\infty$ if no such integer exists.
For an ordinary power family $\{I^t\}_{t\ge0}$,
we write $\dstab(I)$.
For $c<n$, the following result gives sufficient conditions,
in terms of the associated primes of $M_c$, for eventual
stabilization at the minimum depth and for persistence of the minimum depth from
the first index at which it is attained.

\begin{trivlist}
\item\relax
\textbf{Theorem B
(Corollary~\ref{cor:degree-semigroup-practical},
Theorem~\ref{thm:critical-propagation}, and
Lemma~\ref{lem:propagation-grade}).}
\itshape
Assume $c<n$, and put
\[
\sigma(\II)=\min\{t\ge1:(M_c)_t\ne0\}.
\]
By Corollary~\ref{cor:critical-depth}, $\sigma(\II)$ is the first
index at which the depth function attains its minimum value $c$.
\begin{enumerate}[label=\textup{(\arabic*)},leftmargin=2.2em]
\item If there exists $\qq\in\operatorname{Ass}_{\FF}M_c$ such that
$\FF_1\not\subseteq\qq$, then $\depth I_t=c$ for all sufficiently
large $t$.
\item If $\FF_1\not\subseteq\qq$ for all
$\qq\in\operatorname{Ass}_{\FF}M_c$, then $\depth I_t=c$ if and only if $t\ge\sigma(\II)$.
Consequently, $\dstab(\II)=\sigma(\II)$.
\end{enumerate}
\end{trivlist}

We also obtain a more general sufficient condition for eventual
stabilization at the minimum depth in terms of the degree
semigroups of the associated primes of $M_c$
(see Proposition \ref{prop:degree-semigroup-critical}).
If $c=n$, then each $I_t$ is principal and $\dstab(\II)=1$
(see  Proposition \ref{prop:critical-top-boundary}).
If $\RR$ is Cohen--Macaulay and $\FF$ is a domain,
the minimum depth persists from the first index at which it is attained in Corollary \ref{cor:normal-threshold}.
If $\FF$ is moreover normal, then $M_c$ is reflexive
and is determined by its height-one localizations in Proposition \ref{prop:critical-reflexive}.

Ordinary power families and Noetherian descending
filtrations are special cases of Noetherian graded
families. Our approach uses conditions on the Rees
algebra and its special fiber ring to study minimum-depth
attainment and persistence, without requiring an
associated graded ring to be Cohen--Macaulay.
The same approach also yields formulas for the critical
multigraded Betti numbers of the family.

For integral closures of powers of monomial ideals, Hoa and Trung
determined the stable depth and obtained explicit bounds for the
stabilization index~\cite[Lemma~2.5 and Theorem~3.3]{HoaTrungIntegralClosure}.
For edge ideals, persistence of the minimum depth from the first
index at which it is attained is established in
\cite[Lemma~4.1]{MauTrungIntegralClosureEdges}.
We show that, for every nonzero proper monomial ideal
$I\subseteq S$, the depth of $\overline{I^t}$
stabilizes at its minimum $n+1-\ell(I)$
from the first index at which this value is attained
(see Corollary \ref{cor:integral-closure-persistence}).

For a simple graph $G$ on the vertex set
$[N]=\{1,\ldots,N\}$, its \emph{binomial edge ideal} is
\[
J_G=(x_iy_j-x_jy_i:\{i,j\}\in E(G))
\subseteq\kk[x_i,y_i:i\in[N]].
\]
These ideals were introduced independently in
\cite{2010hhhhkr,2011o}.
For complete multipartite graphs, Ohtani in \cite{Ohtani} described primary
decompositions of powers of their binomial edge ideals and proved
that their ordinary and symbolic powers coincide.  The depth functions of powers of binomial edge ideals for complete bipartite  graphs and complete tripartite graphs were determined in \cite{WangTangBipartite} and \cite{WangTangJiangTripartite}, respectively.

Let $G=K_{n_1,\ldots,n_r}$ be a complete
$r$-partite graph with $r\ge3$ and vertex partition
$[N]=V_1\sqcup\cdots\sqcup V_r$, where
$|V_i|=n_i$ and $n_1\ge\cdots\ge n_r\ge1$.
We show that the depth of $J_G^t$ stabilizes at its
minimum value $4$, beginning with the first index at which
this value is attained.
For the ordinary power family of $\{J_G^t\}_{t\ge0}$, write
$\RR_G=\RR(J_G)$ and $\FF_G=\FF(J_G)$, and set
$M_G=\Ext^4_{\RR_G}(\FF_G,\RR_G)$.
\begin{samepage}
The key step is the identification
\(
M_G\cong D_G(-2),
\)
where $D_G$ is an explicitly described graded fractional
ideal of $\FF_G$
(Theorem~\ref{thm:multipartite-reflexive-ideal}).
\end{samepage}
Computing the multigraded components of $D_G$ yields
combinatorial formulas for the exact depth stabilization index
and all critical multigraded Betti numbers
(Theorem~\ref{thm:multipartite-threshold} and
Corollary~\ref{cor:multipartite-critical-betti-row}).
Combined with known depth results, these computations also
determine the complete depth function of $J_G$, namely
$t\mapsto\depth J_G^t$ (Theorem~\ref{thm:multipartite-depth-function}).

Let $s$ be the number of nonsingleton parts of $G$, and set
\[
\theta(G)=
\begin{cases}
2,&\text{if } s=0,\\[1mm]
2+\displaystyle\max\left\{2,
\left\lceil\dfrac{2s}{r-2}\right\rceil\right\},& \text{if } s\ge1.
\end{cases}
\]

\begin{trivlist}
\item\relax
\textbf{Theorem C
(Theorems~\ref{thm:multipartite-threshold}
and~\ref{thm:multipartite-depth-function}).}
\itshape
For every $t\ge1$,
\[
\depth J_G^t=
\begin{cases}
N+2,& \text{if } s=0 \text{ and } t=1,\\
n_1+3,&  \text{if } s=1 \text{ and }  t<\theta(G),\\
n_s+3,&  \text{if } s\ge2 \text{ and }  t=1,\\
5,& \text{if } s\ge2 \text{ and }  2\le t<\theta(G),\\
4,& \text{if } t\ge\theta(G).
\end{cases}
\]
In particular, $\dstab(J_G)=\theta(G)\le8$.
\end{trivlist}

The uniform upper bound $8$ is sharp and is attained exactly when
$r=s=3$ (see Corollary \ref{cor:multipartite-uniform-bound}).
For $r=3$, our depth formula  coincides with the results in \cite{WangTangJiangTripartite}.

The paper is organized as follows. Section \ref{sec:setup} collects notation and preliminaries, and Section \ref{sec:cohomological-socle} proves Theorem A.
Section \ref{sec:stabilization-ext} proves Theorem B and studies
the reflexivity of the critical module.
For complete multipartite graphs with at least three parts,
Section \ref{sec5} explicitly describes the critical modules of the
ordinary power families of their binomial edge ideals.
Section \ref{sec6} utilizes this description to prove Theorem~C.

\section{Setup and Preliminaries}
\label{sec:setup}

\subsection{Noetherian graded families and depth functions}
\label{subsec:basic-notation}

We continue to use the notation and standing assumptions from the Introduction. For a nonzero finitely generated graded $S$-module $M$, its {\it depth} $\depth M$ is the maximum length of a homogeneous $M$-regular sequence contained in $\mm$. We set $\depth0=+\infty$.

The $\mathbb N$-grading on $\RR$ and $\FF$ induced by the
$T$-degree is called the \emph{Rees grading}; explicitly, their $t$-th homogeneous components are, respectively,
\[
\RR_t=I_tT^t \quad \text{and} \quad \FF_t=(I_t/\mm I_t)T^t.
\]
The \emph{analytic spread} of $\II$, denoted by $\ell(\II)$, is defined by
$\ell(\II):=\dim\FF$.

Since $\RR\subseteq S[T]$, the ring $\RR$ is a domain. By graded Nakayama Lemma, $\FF_t\ne0$ for all $t\ge1$, in particular $\FF_1\ne0$. In general, $\FF$ need not be standard graded.
For an ordinary power family $\II'=\{I^t\}_{t\ge0}$, however, $\FF(\II')$
is standard graded; in this case we also write
$\RR(I)=\RR(\II')$ and $\FF(I)=\FF(\II')$.

We recall why the depth function of $\II$ is eventually periodic.
By the Noetherian assumption, there exists an integer $d\ge1$ such
that the Veronese algebra $\RR^{(d)}$ is standard graded and, for each
$0\le a<d$, the graded module
$\bigoplus_{m\ge0}\RR_{dm+a}$ is finitely generated over $\RR^{(d)}$; see
\cite[Theorem~2.1]{HerzogHibiTrungVertexCover}. Applying \cite[Theorem~1.1]{HerzogHibiDepthPowers}
to these graded modules shows that
$\depth I_{dm+a}$ is constant for $m\gg0$. Consequently, the depth
function of every Noetherian graded family is eventually periodic.

For $\qq\in\Spec\FF$, let $\widetilde\qq$ denote its inverse image
under the natural surjection $\RR\twoheadrightarrow\FF$.
For a domain $A$, let $\Frac(A)$ denote its fraction field.

\begin{lemma}
\label{lem:family-dimension}
Let $\II$ be a Noetherian graded family of ideals. Then $\dim\RR=n+1$. Moreover, for every
$\qq\in\Spec \FF$,
\begin{equation*}
\htop_{\RR}\widetilde\qq
=n+1-\dim(\FF/\qq),
\qquad
\htop_{\RR}\aa=n+1-\dim \FF.
\tag{$\ast$}
\label{eq:family-height-dimension}
\end{equation*}
\end{lemma}

\begin{proof}
Choose $0\ne f\in I_1$. Since
$T=(fT)/f\in\Frac(\RR)$, we have
$\Frac(\RR)=\kk(x_1,\ldots,x_n,T)$.
As $\RR$ is a finitely generated $\kk$-algebra,
\cite[(14.G), Corollary~1, p.~91]{MatsumuraCA}
yields $\dim\RR=n+1$.

For $\qq\in\Spec\FF$, we have
$\RR/\widetilde\qq\cong\FF/\qq$.
By the dimension formula for affine domains
\cite[(14.H), Corollary~3(1), p.~92]{MatsumuraCA},
\[
\htop_{\RR}\widetilde\qq
=n+1-\dim(\FF/\qq).
\]
Taking the infimum over $\qq\in\Spec\FF$ yields
$\htop_{\RR}\aa=n+1-\dim\FF$.
\end{proof}

\subsection{Grade, local cohomology, and socles}
\label{subsec:grade-socle}

Let $A$ be a Noetherian ring, $L$ a finitely generated $A$-module, and $J\subseteq A$
an ideal. If $JL\ne L$, the grade $\grade_A(J,L)$ is the maximum
length of an $L$-regular sequence contained in $J$; we set
$\grade_A(J,L)=+\infty$ when $JL=L$.
For a Noetherian local ring $(A,\nn)$, we write
$\depth_A L=\grade_A(\nn,L)$, with $\depth_A0=+\infty$.
We use the standard characterizations
\[
\begin{aligned}
\grade_A(J,L)
&=\inf_{\pp\supseteq J}\depth_{A_{\pp}}L_{\pp}\\
&=\inf\{i:\Ext_A^i(A/J,L)\ne0\}
=\inf\{i:H_J^i(L)\ne0\}.
\end{aligned}
\]
The first two equalities follow from~\cite[Proposition~1.2.10(a) and Theorem~1.2.5]{BrunsHerzogCM}, and the local-cohomological characterization from~\cite[Theorem~6.2.7]{BrodmannSharpLC}.
In particular, if $(A,\nn)$ is local, then
\[
\depth_A L=\inf\{i:H^i_{\nn}(L)\ne0\}.
\]

For any ring $A$, ideal $J\subseteq A$, and $A$-module $L$,
there is a natural isomorphism
\[
\Hom_A(A/J,L)\cong0:_LJ.
\]
In the graded setting, $\Hom$ and $\Ext$ carry their natural
internal gradings, and the above isomorphism is graded.

For a module $L$ over a local ring $(A,\nn)$, we write
$\Soc_A L:=0:_L\nn\cong\Hom_A(A/\nn,L)$ and call it the \emph{socle} of $L$.
For a graded $S$-module $M$, we abbreviate $\Soc M:=0:_M\mm$.
More generally, if $J$ is an ideal of a ring $A$ and $L$ is a nonzero $J$-torsion $A$-module, then $0:_LJ\ne0$. Indeed, choose $0\ne z\in L$ and let $r\ge1$ be the least integer such that $J^rz=0$. Since $J^{r-1}z\ne0$, there exists $a\in J^{r-1}$ with $az\ne0$, and $J(az)=0$.
Since each $H^i_{\mm}(M)$ is $\mm$-torsion, it follows that
\[
H^i_{\mm}(M)\ne0
\quad\Longleftrightarrow\quad
\Soc H^i_{\mm}(M)\ne0.
\]
We use the following standard regular-sequence reduction~\cite[Lemma~1.2.4]{BrunsHerzogCM}.

\begin{lemma}
\label{lem:regular-sequence-reduction}
Let $A$ be a Noetherian ring, let $N$ be a finitely generated $A$-module, and let
$\boldsymbol f=f_1,\ldots,f_c$ be an $A$-regular sequence such that
$(\boldsymbol f)\subseteq\operatorname{Ann}_A N$.
Set $C=A/(\boldsymbol f)$. For the fixed ordered regular sequence,
there is an isomorphism of $C$-modules, natural in $N$,
\[
\Ext_A^c(N,A)\cong\Hom_C(N,C).
\]
\end{lemma}

\subsection{Betti numbers and projective dimension}

Let $M$ be a nonzero finitely generated graded $S$-module.
Its $(i,j)$th \emph{graded Betti number} and $i$th
\emph{total Betti number} are defined by
\[
\beta_{i,j}(M):=\dim_{\kk}\Tor_i^S(M,\kk)_j,
\qquad
\beta_i(M):=\dim_{\kk}\Tor_i^S(M,\kk).
\]
If $S$ is $\mathbb Z^m$-graded with homogeneous
variables and $M$ is graded for this grading,
its $(i,\gamma)$th \emph{multigraded Betti number} is
\[
\beta_{i,\gamma}(M)
:=\dim_{\kk}\Tor_i^S(M,\kk)_\gamma
\qquad(\gamma\in\mathbb Z^m).
\]

The \emph{projective dimension} of $M$ is
$\pd M=\max\{i:\beta_i(M)\ne0\}$.
By the Auslander--Buchsbaum formula
\cite[Theorem~1.3.3]{BrunsHerzogCM},
we have $\pd M+\depth M=n$.
For every nonzero proper homogeneous ideal $I\subset S$,
one has $\beta_{i,j}(I)=\beta_{i+1,j}(S/I)$ for all $i\ge0$
and $j$.
If $I$ is homogeneous for a $\mathbb Z^m$-grading of $S$,
we also have $\beta_{i,\gamma}(I)=\beta_{i+1,\gamma}(S/I)$.
Consequently, $\pd I=\pd(S/I)-1$ and
$\depth I=\depth(S/I)+1$.
In particular, $\depth I=n$ if and only if $I$ is principal.

\section{The Critical Cohomological Socle Module, the minimum depth and Critical Betti Numbers of Noetherian Graded Families}
\label{sec:cohomological-socle}

In this section, we introduce the cohomological socle modules for a Noetherian graded family and identify the module in the critical cohomological degree with a graded $\mathrm{Ext}$ module over the special fiber ring. We then apply this identification to study the minimum depth and critical Betti numbers of the family.

\subsection{The cohomological socle modules and their graded module structure}\label{subsection3.1}
\begin{definition}
\label{def:cohomological-socle-module}
For each $i\ge0$, the $i$-th
\emph{cohomological socle module} of $\II$ is defined as
\[
\CSoc^i(\II):=\bigoplus_{t\ge0}\Soc H^i_{\mm}(I_t).
\]
\end{definition}

Fix $i\ge0$. For any $u,t\ge0$ and $f\in I_u$, multiplication by $f$
induces an $S$-linear map $\mu_{f,t}:I_t\to I_{t+u}$.
We define
\[
(fT^u)\cdot z:=H^i_{\mm}(\mu_{f,t})(z)
\quad \text{for all} \quad  z\in\Soc H^i_{\mm}(I_t).
\]
Since local cohomology is an additive $S$-linear functor,
the induced maps preserve socles and define a graded
$\RR$-module structure on $\CSoc^i(\II)$.
Moreover, $\aa=\mm\RR$ annihilates $\CSoc^i(\II)$,
so the $\RR$-action factors through $\FF=\RR/\aa$,
giving a graded $\FF$-module structure.

\begin{remark}\label{rem:Chu--Herzog--Lu}
Let $n\geq 2$. Then $H^0_{\mm}(S)=H^1_{\mm}(S)=0$, so $H^1_{\mm}(I_t)\cong H^0_{\mm}(S/I_t)$ for all  $t\geq 0$. Moreover, $H^0_{\mm}(I_t)=0$ because $I_t\subseteq S$. Thus, $\CSoc^0(\II)=0$. For any  $t\geq0$,
\[
\begin{aligned}
	\bigl(\CSoc^1(\II)\bigr)_t
	&=\Soc H^1_{\mm}(I_t)\cong\Soc H^0_{\mm}(S/I_t)\\
	&=\Soc(S/I_t)=(I_t:\mm)/I_t.
\end{aligned}
\]
In particular, for the ordinary power family $\II'=\{I^t\}_{t\ge0}$, these identifications yield
a natural isomorphism of graded $\FF(\II')$-modules
between $\CSoc^1(\II')$ and the socle module
$\operatorname{Soc}(I)$ studied by Chu, Herzog and Lu
in \cite{ChuHerzogLu}.
\end{remark}

By Subsection \ref{subsec:grade-socle}, for all $t\ge0$,
\begin{equation*}
	\depth I_t=\inf\{i\ge0:(\CSoc^i(\II))_t\ne0\}. \tag{\dag}
	\label{eq:depth-socle-characterization}
\end{equation*}
Hence, the Hilbert functions of the modules $\{\CSoc^i(\II)\}_{i\ge0}$ completely determine the depth function $t\mapsto\depth I_t$. The following proposition establishes a property of this family, and this property will be used later.

\begin{proposition}\label{prop:cohomological-socle-rees}
For all $q\ge0$,  the following statements hold.
\begin{itemize}
  \item[{\em (1)}] For all $t\geq 0$, there is a natural $S$-module isomorphism
	\[
	\bigl(H^q_{\aa}(\RR)\bigr)_t\cong H^q_{\mm}(I_t),
	\]
and the graded $\RR$-module $H^q_{\aa}(\RR)$ is concentrated in nonnegative Rees degrees.
  \item[{\rm (2)}]  There are natural graded $\FF$-module isomorphisms
	\[
	\CSoc^q(\II) \cong 0:_{H^q_{\aa}(\RR)}\aa\cong \Hom_{\RR}\!\left(\FF,H^q_{\aa}(\RR)\right).
	\]
\end{itemize}
\end{proposition}

\begin{proof}
(1) Since $\RR_0=S$ and $\aa=\mm\RR$, we have $\aa\cap\RR_0=\mm$, and $\aa$ is generated by elements of Rees degree zero. Thus, \cite[Lemma 14.1.12]{BrodmannSharpLC} implies natural $S$-module isomorphisms
\[
\bigl(H^q_{\aa}(\RR)\bigr)_t \cong H^q_{\mm}(\RR_t)= H^q_{\mm}(I_tT^t)  \cong H^q_{\mm}(I_t) \quad\text{for all} \quad t\geq 0.
\]
Moreover, for $t<0$, $\RR_t=0$, so the same lemma gives $\bigl(H^q_{\aa}(\RR)\bigr)_t=0$, as desired.

(2) Let $\phi_t:H^q_{\mm}(I_t)\xrightarrow{\cong}\bigl(H^q_{\aa}(\RR)\bigr)_t$ be the inverse of the isomorphism in (1). By the naturality of these isomorphisms and the compatibility of graded local cohomology with shifts \cite[Remark 14.1.10(ii)]{BrodmannSharpLC}, the following diagram commutes for all $u,t\geq0$ and $f\in I_u$:
\[
\begin{array}{ccc}
H^q_{\mm}(I_t)
&\xrightarrow{H^q_{\mm}(\mu_{f,t})}&
H^q_{\mm}(I_{t+u})\\
\big\downarrow{\scriptstyle\phi_t}&&\big\downarrow{\scriptstyle\phi_{t+u}}\\
\bigl(H^q_{\aa}(\RR)\bigr)_t
&\xrightarrow{\ fT^u\ }&
\bigl(H^q_{\aa}(\RR)\bigr)_{t+u}.
\end{array}
\]
Since each $\phi_t$ is $S$-linear, it restricts to an isomorphism on socles. Thus, for every $t\geq0$,
\[
\operatorname{Soc}H^q_{\mm}(I_t)
\cong
\left(0:_{H^q_{\aa}(\RR)}\mm\right)_t
=
\left(0:_{H^q_{\aa}(\RR)}\aa\right)_t,
\]
where the equality follows from $\aa=\mm\RR$. The commutativity of the above diagrams shows that these isomorphisms are compatible with the $\RR$-action. By (1), $H^q_{\aa}(\RR)$ is concentrated in nonnegative degrees. Hence, they assemble into a natural isomorphism of graded $\RR$-modules
\[
\CSoc^q(\II)
\cong
0:_{H^q_{\aa}(\RR)}\aa.
\]
Since both sides are annihilated by $\aa$, this is also an isomorphism of graded $\FF$-modules. Finally, the natural graded $\FF$-module isomorphism
\[
0:_{H^q_{\aa}(\RR)}\aa
\cong
\Hom_{\RR}\!\left(\FF,H^q_{\aa}(\RR)\right)
\]
from Subsection~\ref{subsec:grade-socle} completes the proof.
\end{proof}

\subsection{The critical cohomological socle module}
Set
\[
c:=\grade_{\RR}(\aa,\RR) \quad \text{and} \quad g:=\htop_{\RR}\aa.
\]
Since $\RR\subseteq S[T]$ is a domain and $0\ne x_1\in\aa$, the element $x_1$ is $\RR$-regular, so $c\ge1$. The standard inequality between grade and height gives $c\le g$. Since $\aa=(x_1,\ldots,x_n)\RR$ is generated by $n$ elements, one has $g\le n$. Thus $1\le c\le g\le n$.

We have shown, using the definition of grade and Proposition \ref{prop:cohomological-socle-rees}, that $\CSoc^q(\II)=0$ for all $0\le q<c$. Thus, $\CSoc^c(\II)$ is the first cohomological socle module that can be nonzero. We call it the \emph{critical cohomological socle module} of $\II$, and call $c$ the \emph{critical depth} of $\II$.

Consider the graded Ext module
\[
M_c:=\Ext^c_{\RR}(\FF,\RR).
\]
The following theorem identifies $M_c$ naturally with the critical
cohomological socle module $\CSoc^c(\II)$.

\begin{theorem} \label{thm:critical-grade}
There are natural graded $\FF$-module isomorphisms
\[
\CSoc^c(\II) \cong M_c \cong \Hom_{\RR}\!\left(\FF,H^c_{\aa}(\RR)\right) \cong 0:_{H^c_{\aa}(\RR)}\aa.
\]
These isomorphisms are homogeneous for the Rees grading and for every $\mathbb Z^m$-grading of $S$ with homogeneous variables for which all $I_t$ are homogeneous. In particular, $M_c$ is a nonzero, finitely generated graded $\FF$-module concentrated in nonnegative Rees degrees.
\end{theorem}

\begin{proof}
By the characterization of grade in terms of Ext, $M_c=\Ext^c_{\RR}(\FF,\RR)\ne0$.

Consider the composite functor $\Hom_{\RR}(\FF,-)\circ\Gamma_{\aa}$. Since $\aa\FF=0$, this composite is naturally isomorphic to $\Hom_{\RR}(\FF,-)$. Furthermore,  $\Gamma_{\aa}$ preserves injectives by \cite[Proposition 2.1.4]{BrodmannSharpLC}. Consequently, the Grothendieck spectral sequence \cite[Theorem 5.8.3]{Weibel} implies that
\[
E_2^{p,q} = \Ext^p_{\RR}\bigl(\FF,H^q_{\aa}(\RR)\bigr) \Longrightarrow \Ext^{p+q}_{\RR}(\FF,\RR) \quad \text{for all} \quad p,q\geq 0.
\]
Since $H^q_{\aa}(\RR)=0$ for all $q<c$, the only nonzero term along the diagonal $p+q=c$ is  $E_2^{0,c}=\Hom_{\RR}(\FF,H^c_{\aa}(\RR))$.
The incoming differentials at $(0,c)$ vanish by the first-quadrant
condition, and the outgoing differentials vanish because their targets
lie in rows $q<c$. Thus $E_2^{0,c}=E_\infty^{0,c}$, and the induced
filtration on $\Ext^c_{\RR}(\FF,\RR)$ has only one nonzero successive
quotient.
Thus the edge homomorphism yields a natural $\RR$-module isomorphism
\[
M_c \cong \Hom_{\RR}\!\left(\FF,H^c_{\aa}(\RR)\right).
\]
Since $\aa\FF=0$, the module $\Hom_{\RR}(\FF,H^c_{\aa}(\RR))$ is annihilated by $\aa$, and the edge isomorphism shows that the same holds for $M_c$. Hence the edge isomorphism is also an isomorphism of $\FF$-modules. Proposition \ref{prop:cohomological-socle-rees} then gives the natural graded $\FF$-module isomorphisms
\[
\Hom_{\RR}\!\left(\FF,H^c_{\aa}(\RR)\right)
\cong 0:_{H^c_{\aa}(\RR)}\aa
\cong \CSoc^c(\II).
\]
All constructions above respect the Rees grading and any additional grading of $S$ with homogeneous variables under which all $I_t$ are homogeneous. Thus, all the displayed isomorphisms are homogeneous.

Since $\RR$ is Noetherian and $\FF = \RR/\aa$ is a finitely generated $\RR$-module, the module $M_c = \Ext^c_{\RR}(\FF,\RR)$ is finitely generated over $\RR$, and hence over
$\FF$. Finally, Proposition \ref{prop:cohomological-socle-rees} shows that $M_c$ is concentrated in nonnegative Rees degrees. This completes the proof.
\end{proof}

In view of this natural graded isomorphism $\CSoc^c(\II) \cong M_c$, we call $M_c$
the \emph{critical module} of $\II$.

The following corollary shows that the critical depth $c$ is precisely the minimum value of the depth function of $\II$, and gives a criterion for determining the indices at which this minimum is attained.
\begin{corollary}\label{cor:critical-depth}
For all $t\ge0$, $\depth I_t=c$ if and only if $(M_c)_t\ne0$. Moreover,
\[
\min_{t\ge1}\depth I_t=c.
\]
\end{corollary}

\begin{proof}
	The vanishing $\CSoc^q(\II)=0$ for all $q<c$, together with
	\eqref{eq:depth-socle-characterization} and
	Theorem \ref{thm:critical-grade}, implies the asserted equivalence and the lower bound $\depth I_t\geq c$.
	
	If $c<n$, then
	\[
	(M_c)_0
	\cong
	\Soc H^c_{\mm}(S)=0,
	\]
	while $M_c\ne0$ and is concentrated in nonnegative Rees degrees. Hence $(M_c)_t\ne0$ for some $t\ge1$. If $c=n$, then $\depth I_1\ge n$, while trivially $\depth I_1\le n$. Thus, $\depth I_1=n=c$. It follows that $\min_{t\ge1}\depth I_t=c$ in all cases.
\end{proof}

Combining Corollary~\ref{cor:critical-depth} with $c\le g$ and
\eqref{eq:family-height-dimension}, we obtain the following inequality.

\begin{corollary}\label{cor:family-burch}
One has $$\min\limits_{t\ge1}\depth I_t = c \le g = n+1-\ell(\II).$$
\end{corollary}

For the ordinary power family $\II=\{I^t\}_{t\ge0}$,
the above inequality reduces to
\[
\ell(I)\le n-\inf_{t\ge1}\depth S/I^t,
\]
which is precisely Burch's inequality
\cite[Corollary, p.~373]{BurchAnalyticSpread}.

By Corollary~\ref{cor:critical-depth}, the minimum depth
$c$ is attained for some $t\ge1$. We denote by
$\sigma(\II)$ the first index at which the depth
function attains this minimum, namely,
\[
\sigma(\II):=\min\{t\ge1:\depth I_t=c\}
=\min\{t\ge1:(M_c)_t\ne0\}.
\]
In particular, for the ordinary power family
$\{I^t\}_{t\ge0}$, we write $\sigma(I)$ for
$\sigma(\II)$.

\medskip
The following proposition completely characterizes the depth function in the boundary case $c=n$.

\begin{proposition}\label{prop:critical-top-boundary}
The following statements are equivalent$:$\\[-0.4cm]
\begin{enumerate}
\item[\rm (1)] $c=n$$;$\\[-0.4cm]
\item[\rm (2)] $\depth I_t=n$ for all $t\ge0$$;$\\[-0.4cm]
\item[\rm (3)] $I_t$ is principal for all $t\ge1$.\\[-0.4cm]
\end{enumerate}
Under these equivalent conditions, $\dstab(\II)=\sigma(\II)=1$.
\end{proposition}

\begin{proof}
By Corollary~\ref{cor:critical-depth},
$c=\min_{t\ge1}\depth I_t$. Since each $I_t$ has depth
at most $n$, the equality $c=n$ holds if and only if
$\depth I_t=n$ for every $t\ge1$. As $I_0=S$ and
$\depth S=n$, this is equivalent to \textup{(2)}.
Since $0\ne I_t\subsetneq S$ for every $t\ge1$,
the equivalence of \textup{(2)} and \textup{(3)} follows
from the depth criterion for nonzero proper homogeneous
ideals recalled in Section~\ref{sec:setup}. Under these
equivalent conditions, $\depth I_t=c=n$ for all $t\ge1$,
so the definitions give $\dstab(\II)=\sigma(\II)=1$.
\end{proof}

\subsection{The critical Betti numbers}

When $S$ is $\mathbb Z^m$-graded with homogeneous variables
and every $I_t$ is homogeneous for this grading, we write
$\bigl(\CSoc^i(\II)\bigr)_{t,\gamma}$ for the
$\gamma$-component of $\Soc H^i_{\mm}(I_t)$, where $t$
denotes the Rees degree.

By Corollary \ref{cor:critical-depth} and the Auslander--Buchsbaum formula, set
\[
p:=n-c=\max_{t\ge0}\pd I_t.
\]
For each $t\ge0$, we call the Betti numbers of $I_t$
in homological degree $p$ its \emph{critical Betti numbers}.
More precisely, $\beta_p(I_t)$ is its \emph{critical total
Betti number}, and $\beta_{p,j}(I_t)$ with $j\in\mathbb Z$
are its \emph{critical graded Betti numbers}.
When $S$ is $\mathbb Z^m$-graded with homogeneous
variables and every $I_t$ is homogeneous for this grading,
$\beta_{p,\gamma}(I_t)$ with $\gamma\in\mathbb Z^m$
are its \emph{critical multigraded Betti numbers}.
We now show that the critical module $M_c$ determines
these Betti numbers for all $t$.

\begin{corollary} \label{cor:critical-betti-row}
Suppose that $S$ is $\mathbb Z^m$-graded with homogeneous
variables and that every $I_t$ is homogeneous for this grading. Put
$\omega=\sum_{i=1}^n\deg_{\mathbb Z^m}x_i$.
Then, for all $t\ge0$ and $\gamma\in\mathbb Z^m$,
\[
\beta_{p,\gamma}(I_t)
=\dim_{\kk}\bigl(\CSoc^c(\II)\bigr)_{t,\gamma-\omega}
=\dim_{\kk}(M_c)_{t,\gamma-\omega}.
\]
Consequently, $\beta_p(I_t)=\dim_{\kk}(M_c)_t$, which is
nonzero if and only if $\depth I_t=c$. In that case, the critical Betti numbers of $I_t$ are
precisely its \emph{top Betti numbers}, namely those in
homological degree $\pd I_t$.
The standard grading is recovered by taking $m=1$ and
$\deg_{\mathbb Z}x_i=1$ for all $i$.
\end{corollary}

\begin{proof}
Fix $t\ge0$. We endow $S$ and $I_t$ with a  $\mathbb Z\times\mathbb Z^m$-grading, where the first component is the standard degree and $\deg x_i=(1,\deg_{\mathbb Z^m}x_i)$.
Put $\eta=(n,\omega)$. For a graded $\kk$-vector space $V$ over this group, write
\[
V^\vee=\bigoplus_{\alpha}\Hom_{\kk}(V_{-\alpha},\kk),
\]
and set $H=H^c_{\mm}(I_t)$. Write $\beta_{p,(j,\gamma)}(I_t) :=\dim_{\kk}\Tor_p^S(I_t,\kk)_{(j,\gamma)}$ for the Betti numbers with respect to this grading.

For each standard degree $j$, the component $H_j$ is
finite-dimensional. Hence every component
$H_{(j,\gamma)}$ is finite-dimensional, and graded
biduality gives $H\cong(H^\vee)^\vee$.
By graded local duality,
\[
H^\vee\cong\Ext_S^p(I_t,S(-\eta))
\]
see \cite[Theorem 3.6.19 and Example 3.6.10]{BrunsHerzogCM}. Since the Ext module is finitely generated,
$H^\vee\otimes_S\kk$ is finite-dimensional, and hence
\(
(H^\vee\otimes_S\kk)^{\vee\vee} \cong H^\vee\otimes_S\kk.
\)
Thus, using the graded identification
$\Soc H\cong\Hom_S(\kk,H)$ and the graded
Hom--tensor adjunction, we obtain
\[
\begin{aligned}
	(\Soc H)^\vee &\cong\Hom_S(\kk,(H^\vee)^\vee)^\vee\cong(H^\vee\otimes_S\kk)^{\vee\vee}
	\cong H^\vee\otimes_S\kk\cong\Ext_S^p(I_t,S(-\eta))\otimes_S\kk.
\end{aligned}
\]

Let $F_\bullet$ be a minimal free resolution of $I_t$
for this grading. By the definition of $p$, we have
$\pd I_t\le p$, so $F_{p+1}=0$. Minimality implies
that the differentials in the dual complex vanish after
tensoring with $\kk$. Hence
\[
\Ext_S^p(I_t,S(-\eta))\otimes_S\kk
\cong\bigoplus_{j,\gamma}
\kk\bigl((j,\gamma)-\eta\bigr)^{\beta_{p,(j,\gamma)}(I_t)}.
\]
Comparing the graded components gives
\[
\beta_{p,(j,\gamma)}(I_t)
=\dim_{\kk}(\Soc H)_{(j-n,\gamma-\omega)}.
\]
Summing over the standard degrees $j$, we obtain
\[
\beta_{p,\gamma}(I_t)
=\sum_{j\in\mathbb Z}\beta_{p,(j,\gamma)}(I_t)
=\dim_{\kk}\bigl(\Soc H^c_{\mm}(I_t)\bigr)_{\gamma-\omega}.
\]
These sums are finite: $\Tor_p^S(I_t,\kk)$ is
finite-dimensional, and the preceding socle-dual
isomorphism shows that $\Soc H$ is finite-dimensional,
since $\Ext_S^p(I_t,S(-\eta))$ is finitely generated.

By the definition of $\CSoc^c(\II)$ and
Theorem~\ref{thm:critical-grade}, we obtain
\[
\beta_{p,\gamma}(I_t)
=\dim_{\kk}\bigl(\CSoc^c(\II)\bigr)_{t,\gamma-\omega}
=\dim_{\kk}(M_c)_{t,\gamma-\omega}.
\]
Summing over $\gamma$ gives
$\beta_p(I_t)=\dim_{\kk}(M_c)_t$. By
Corollary~\ref{cor:critical-depth}, the latter is nonzero
if and only if $\depth I_t=c$. In that case,
$\pd I_t=p$, so the critical Betti numbers of $I_t$
are precisely its top Betti numbers.
\end{proof}

\section{Critical Depth Stabilization and Reflexivity of the Critical Module}\label{sec:stabilization-ext}

We use the critical module $M_c$ to give criteria for stabilization of
the depth function of $\II$ at its minimum $c$. We also study when the
depth remains equal to $c$ from the first index at which it attains this
value. We conclude with a reflexivity result for $M_c$ that we use in
Section~\ref{sec5} to describe the critical modules explicitly.

Recall that Proposition \ref{prop:critical-top-boundary} completely determines the depth function of $\II$ in the case $c=n$. Unless otherwise stated, we assume $c<n$ in this section.
By Theorem \ref{thm:critical-grade}, the critical module $M_c$
is naturally isomorphic to the critical cohomological socle module:
\[
\CSoc^c(\II)\cong M_c=\Ext^c_{\RR}(\FF,\RR).
\]
By Corollary \ref{cor:critical-depth}, the nonzero Rees degrees of $M_c$
are precisely the indices at which the depth function attains its minimum
value $c$. We therefore set
\[
\Delta(\II):=\{t\ge1:(M_c)_t\ne0\}.
\]
Clearly, $\sigma(\II)=\min\Delta(\II)$.

We define the \emph{critical-depth stabilization threshold} of $\II$ by
\[
\tau(\II):=\inf\bigl\{N\ge1:t\in\Delta(\II)\text{ for all }t\ge N\bigr\},
\]
with $\inf\varnothing=+\infty$. For an ordinary power family $\{I^t\}_{t\geq0}$, we write $\tau(I)$ for $\tau(\II)$.  It is immediate from the definitions that $\tau(\II)<+\infty$ if and only
if the depth function stabilizes at $c$, in which case
$\tau(\II)=\dstab(\II)$. For a homogeneous ideal $I\subseteq S$,  Brodmann's theorem shows $\dstab(I)<+\infty$, whereas \cite[Theorem 4.1]{HerzogHibiDepthPowers} shows that the stable depth may be strictly larger than the minimum depth. In that case, $\tau(I)=+\infty$. Thus, $\tau(\II)$ and $\dstab(\II)$ need not coincide.

\subsection{Criteria for eventual attainment of the critical depth}
We first characterize the associated primes of $M_c$ in terms of local depths of $\RR$. Recall that, for $\qq\in\Spec\FF$, $\widetilde\qq$ denotes the inverse
image of $\qq$ under the natural surjection $\RR\twoheadrightarrow\FF$.

\begin{lemma}
	\label{lem:critical-associated-primes}
	For any $\qq\in\Spec\FF$, one has $\qq\in\operatorname{Ass}_{\FF}M_c$
	if and only if $\depth\RR_{\widetilde\qq}=c$.
\end{lemma}

\begin{proof}
Fix $\qq\in\Spec \FF$, and let $\kappa(\qq)$ denote the residue field of $\FF_{\qq}$. Since $\FF$ is Noetherian and $M_c$ is a finitely generated graded $\FF$-module, one has
\[
\qq\in\operatorname{Ass}_{\FF} M_c
\Longleftrightarrow
\qq\FF_{\qq}\in\operatorname{Ass}_{\FF_{\qq}} (M_c)_{\qq}
\Longleftrightarrow
\Hom_{\FF_{\qq}}\!\left(\kappa(\qq),(M_c)_{\qq}\right)\ne0.
\]

Since $c=\grade_{\RR}(\aa,\RR)$ and $\aa\subseteq\widetilde\qq$,
localizing an $\RR$-regular sequence of length $c$ contained in $\aa$
yields an $\RR_{\widetilde\qq}$-regular sequence
$f_1,\ldots,f_c\in\aa\RR_{\widetilde\qq}$. Set
$A=\RR_{\widetilde\qq}$ and $C=A/(f_1,\ldots,f_c)$. By localization
of $\Ext$ and Lemma~\ref{lem:regular-sequence-reduction},
\[
(M_c)_{\qq}
\cong
\Ext_A^c(\FF_{\qq},A)
\cong
\Hom_C(\FF_{\qq},C).
\]
Hence Hom-tensor adjunction implies that
\[
\Hom_{\FF_{\qq}}\!\left(\kappa(\qq),(M_c)_{\qq}\right)\cong \Hom_{\FF_{\qq}}\!\left(\kappa(\qq),\Hom_C(\FF_{\qq},C)\right)\cong \Hom_C(\kappa(\qq),C).
\]
Since $C$ is local with residue field $\kappa(\qq)$, the latter is nonzero if and only if $\depth C=0$. As $\depth C=\depth A-c$, this is equivalent to $\depth\RR_{\widetilde\qq}=c$. This completes this lemma.
\end{proof}

For a homogeneous prime $\qq\subset\FF$, set
\[
\Gamma_{\qq}:=\{t\ge0:(\FF/\qq)_t\ne0\}.
\]
Since $\FF/\qq$ is a finitely generated graded $\kk$-algebra and a domain, $\Gamma_{\qq}$ is a finitely generated additive submonoid of $\mathbb Z_{\ge0}$. Recall that a \emph{numerical semigroup} is an additive submonoid of $\mathbb Z_{\ge0}$ whose complement in $\mathbb Z_{\ge0}$ is finite; see \cite[Chapter~1, Section~1]{RosalesGarciaSanchezNumericalSemigroups}.

Since $M_c$ is a finitely generated graded $\FF$-module, its associated primes are homogeneous by \cite[Lemma 1.5.6(b)(ii)]{BrunsHerzogCM}. Hence Lemma \ref{lem:critical-associated-primes} shows that any $\qq\in\Spec\FF$ satisfying $\depth\RR_{\widetilde\qq}=c$ is homogeneous. Based on this result, the following proposition provides a condition guaranteeing that  $\tau(\II)<+\infty$.

\begin{proposition}\label{prop:degree-semigroup-critical}
Suppose there exists a homogeneous prime $\qq\in\Spec\FF$ such that $\depth\RR_{\widetilde\qq}=c$ and $\Gamma_{\qq}$ is a numerical semigroup. Then
	\[
	\tau(\II)=\dstab(\II)<+\infty.
	\]
\end{proposition}

\begin{proof}
By Lemma \ref{lem:critical-associated-primes}, $\qq\in\operatorname{Ass}_{\FF}M_c$. Hence there exists a homogeneous element $z\in M_c$ such that $\operatorname{Ann}_{\FF}z=\qq$.
Without loss of generality, we may assume that $z\in(M_c)_e$. Multiplication by $z$ induces a graded embedding
	\[
	(\FF/\qq)(-e)\hookrightarrow M_c.
	\]
Consequently, $(M_c)_t\ne0$ whenever $t-e\in\Gamma_{\qq}$. Since $\Gamma_{\qq}$ is a numerical semigroup, $(M_c)_t\ne0$ for all $t\gg0$. By Corollary \ref{cor:critical-depth}, $\depth I_t=c$ for all $t\gg0$. Hence $\tau(\II)=\dstab(\II)<+\infty$.
\end{proof}

The above proposition yields  the following practical criteria for $\tau(\II)<+\infty$.

\begin{corollary} \label{cor:degree-semigroup-practical}
Each of the following conditions implies that $\tau(\II)=\dstab(\II)<+\infty$, or equivalently, that  $\depth I_t=c$ for all  $t\gg0$:\\[-0.4cm]
\begin{enumerate}[label=\textup{(\arabic*)},leftmargin=2.2em]
\item There exists a prime ideal $\qq\in\Spec\FF$ such that $\depth\RR_{\widetilde\qq}=c$ and $\FF_1\not\subseteq\qq$.\\[-0.4cm]

\item $c=g$, and there exists a prime ideal $\qq\in\operatorname{Min}\FF$ such that $\dim \FF/\qq=\dim \FF$ and $\gcd\{t>0:(\FF/\qq)_t\ne0\}=1$.\\[-0.4cm]
\end{enumerate}

In particular, if $\FF$ is a domain and $\depth\RR_{\aa}=c$, then $\tau(\II)=\dstab(\II)<+\infty$.
\end{corollary}

\begin{proof}
For \textup{(1)}, Lemma \ref{lem:critical-associated-primes} shows that
$\qq\in\operatorname{Ass}_{\FF}M_c$, so $\qq$ is homogeneous.
Since $\FF_1\not\subseteq\qq$, we have $1\in\Gamma_{\qq}$ and hence
$\Gamma_{\qq}=\mathbb Z_{\ge0}$, so
Proposition~\ref{prop:degree-semigroup-critical} applies.

For \textup{(2)}, the minimal prime $\qq$ is homogeneous, and
\eqref{eq:family-height-dimension} implies that
\[
\htop_{\RR}\widetilde\qq = n+1-\dim \FF/\qq = n+1-\dim \FF = g =c.
\]
A regular sequence of length $c$ in $\aa$ remains regular after localization, so
$c\le\depth\RR_{\widetilde\qq}\le \dim\RR_{\widetilde\qq}=c$.
Hence $\depth\RR_{\widetilde\qq}=c$. By \cite[Lemma 2.1]{RosalesGarciaSanchezNumericalSemigroups}, the gcd
assumption implies that $\Gamma_{\qq}$ is a numerical semigroup.
Hence,  the assertion can be deduced from Proposition \ref{prop:degree-semigroup-critical}.

For the final assertion, take $\qq=(0)$. Since $\FF$ is a domain and $\FF_1\ne0$, one has $\FF_1\not\subseteq\qq$. Moreover, $\widetilde\qq=\aa$, so
\textup{(1)} applies.
\end{proof}

\subsection{Persistence from the first attainment of the minimum depth}
For a Noetherian graded family of ideals $\II$,  the following example shows that $\sigma(\II)=\tau(\II)$ does not necessarily hold.

\begin{example}
	\label{ex:degree-semigroup-gap}
	By \cite[Theorem~4.1]{HaNguyenTrungTrungDepthFunctions}, there exists a
	monomial ideal $Q$ in a polynomial ring $S$ such that
	\[
	\depth Q^t=
	\begin{cases}
		2, & t=1,3,\\
		1, & t=2\text{ or }t\ge4.
	\end{cases}
	\]
Thus, for the ordinary power family $\II=\{Q^t\}_{t\ge0}$, one has that $c=1$,
\[
\Delta(\II)=\{2\}\cup\{4,5,6,\ldots\}
	\quad \text{and} \quad
	\sigma(\II)=2<4=\tau(\II)=\dstab(\II).
	\]
\end{example}

We now provide a sufficient condition for the equality $\sigma(\II)=\tau(\II)$.
Recall that a finitely generated module $L$ over a domain $A$ is torsion-free
if the natural map $L\to L\otimes_A\Frac(A)$ is injective.

\begin{theorem}
	\label{thm:critical-propagation}
	Assume that $0:_{M_c}(\FF_1\FF)=0$. Then
	$t\in\Delta(\II)$ implies $t+1\in\Delta(\II)$ for all $t\ge1$.
	Consequently,
	\[
	\dstab(\II)=\tau(\II)=\sigma(\II).
	\]
Moreover, if $\FF$ is a domain and $M_c$ is torsion-free, then the hypothesis is
	automatically satisfied.
\end{theorem}
\begin{proof}
If $0\ne z\in(M_c)_t$, then $\FF_1z\ne0$. Otherwise $(\FF_1\FF)z=0$, which  contradicts the assumption that $0:_{M_c}(\FF_1\FF)=0$. Hence $(M_c)_{t+1}\ne0$, proving the first assertion.
	
	Starting with $(M_c)_{\sigma(\II)}\ne0$ and iterating shows $\Delta(\II)=\{t\in\mathbb Z_{\ge1}:t\ge\sigma(\II)\}$. By Corollary \ref{cor:critical-depth},
	one has $\tau(\II)=\sigma(\II)$ and $\depth I_t=c$ for  all $t\ge\sigma(\II)$, which implies that
	$\dstab(\II)=\tau(\II)=\sigma(\II)$.
	
Now assume that  $\FF$ is a domain and $M_c$ is torsion-free. For any  $0\neq b\in \FF_1$, the torsion-freeness  of $M_c$ implies that $0:_{M_c}b=0$. Hence $0:_{M_c}(\mathcal F_1\mathcal F)=0$, as desired.
\end{proof}

In the following, we provide an equivalent characterization for the condition in Theorem \ref{thm:critical-propagation}  to hold.
\begin{lemma} \label{lem:propagation-grade}
 One has that $0:_{M_c}(\FF_1\FF)=0$ if and only if $\operatorname{grade}_{\mathcal R}(\mathfrak a+\mathcal R_1\mathcal R,\mathcal R)>c$.
\end{lemma}
\begin{proof}
Set $J=\FF_1\FF$. Since $0:_{M_c}J\cong\Hom_{\FF}(\FF/J,M_c)$ and
$\operatorname{Supp}_{\FF}(\FF/J)=\{\qq\in\Spec\FF\mid J\subseteq\qq\}$,
\cite[Exercise~1.2.27]{BrunsHerzogCM} shows that $0:_{M_c}J=0$
if and only if no associated prime of $M_c$ contains $J$.
	By Lemma~\ref{lem:critical-associated-primes}, this is equivalent to
	$\depth\RR_{\widetilde\qq}>c$ for every $\qq\in\Spec\FF$ containing $J$,
	since $\depth\RR_{\widetilde\qq}\ge c$ for every $\qq\in\Spec\FF$.
	The inverse image of $J$ in $\RR$ is $\aa+\RR_1\RR$, so the local
	characterization of grade gives the result.
\end{proof}

The following example shows that the condition in
Theorem~\ref{thm:critical-propagation} is not necessary, even
for ordinary powers.
\begin{example}
Let $S=\kk[x,y]$, $\mm=(x,y)$, and
$I=(x^4,x^3y,xy^3,y^4)$. Since $I$ is $\mm$-primary,
$\depth I^t=1$ for all $t\ge1$. Thus
$c=\sigma(I)=\tau(I)=\dstab(I)=1$.

Set $u=x^2y^2$. Then $u\in(I:\mm)\setminus I$ and
$uI\subseteq I^2$. By Remark~\ref{rem:Chu--Herzog--Lu}
and Theorem~\ref{thm:critical-grade}, the class $u+I$
corresponds to a nonzero element $z\in(M_1)_1$.
Since the isomorphism is $\FF$-linear and $uI\subseteq I^2$,
we have $\FF_1z=0$. Hence
$0:_{M_1}(\FF_1\FF)\ne0$, although $\tau(I)=\sigma(I)$.
\end{example}

 Theorem \ref{thm:critical-propagation} and Lemma \ref{lem:propagation-grade} yield the following practical criteria for $\tau(\II)=\sigma(\II)$.
\begin{corollary}	\label{cor:normal-threshold}
	Assume that $\RR$ is Cohen--Macaulay and that $\FF$ is a domain. Then
	\[
	\dstab(\II)=\tau(\II)=\sigma(\II).
	\]
Moreover, for every $t\ge1$,
\[
\depth I_t=n+1-\ell(\II)
\quad\Longleftrightarrow\quad t\ge\sigma(\II).
\]
\end{corollary}

\begin{proof}
Since $\FF=\RR/\aa$ is a domain, $\aa$ is prime. As $\RR$ is Cohen--Macaulay, $c=\htop_{\RR}\aa$. Set $\mathfrak b=\aa+\RR_1\RR$. Since $\FF_1\ne0$, every prime containing $\mathfrak b$ strictly contains $\aa$ and hence has height at least $c+1$. Thus $\htop_{\RR}\mathfrak b\ge c+1$. Since $\RR$ is Cohen--Macaulay, $\grade_{\RR}(\mathfrak b,\RR)=\htop_{\RR}\mathfrak b>c$. Theorem~\ref{thm:critical-propagation} and Lemma~\ref{lem:propagation-grade} now yield $\dstab(\II)=\tau(\II)=\sigma(\II)$. Finally, $c=g=n+1-\ell(\II)$ by Corollary~\ref{cor:family-burch} and the Cohen--Macaulay property of $\RR$, so the last assertion follows from Corollary~\ref{cor:critical-depth}.
\end{proof}

\medskip
Integral closures of powers of monomial ideals provide an application
of the grade criterion beyond ordinary powers. The following corollary
also includes the boundary case $c=n$.

\begin{corollary}\label{cor:integral-closure-persistence}
Let $I\subsetneq S$ be a nonzero monomial ideal, and set
$\II=\{\overline{I^t}\}_{t\ge0}$. Then $\II$ is a Noetherian graded
family with
\[
c=\min_{t\ge1}\depth\overline{I^t}=n+1-\ell(I),
\]
and, for every $t\ge1$,
\[
\depth\overline{I^t}=c
\quad\Longleftrightarrow\quad
t\ge\sigma(\II).
\]
In particular, $\dstab(\II)=\sigma(\II)$.
\end{corollary}

\begin{proof}
By \cite[Propositions~5.2.4 and~5.3.4]{2006hs},
$\RR=\bigoplus_{t\ge0}\overline{I^t}T^t$ is the
module-finite normalization of $\RR(I)$. Thus $\II$
is Noetherian. Since $I$ is monomial, $\RR(I)$ is an
affine monoid ring, and its normalization $\RR$ is a normal
affine monoid ring. Hence $\RR$ is Cohen--Macaulay by
Hochster's theorem \cite[Theorem~6.10]{2009bg}.
By \cite[Theorem~5.6(i)]{DichiSangareFiltrations},
$\ell(\II)=\ell(I)$.
The dimension formula in Lemma~\ref{lem:family-dimension}
and the Cohen--Macaulay property of $\RR$ therefore give
\[
c=g=n+1-\ell(I).
\]
Corollary~\ref{cor:critical-depth} identifies this value
with the minimum depth. If $c=n$, the conclusion follows
from Proposition~\ref{prop:critical-top-boundary}, so assume
$c<n$.

By \cite[Proposition~5.3.4]{2006hs}, there exists $r\ge1$
such that $\overline{I^t}=I\overline{I^{t-1}}$ for all
$t>r$. Consequently, $\RR_t=\RR_1\RR_{t-1}$ for all $t>r$.
Set $\mathfrak b=\aa+\RR_1\RR$ and
$\mathfrak M=\mm\RR+\RR_+$.
Since $\RR_t\subseteq\RR_1\RR$ for all $t>r$,
we have $\sqrt{\mathfrak b}=\mathfrak M$.
As $\RR$ is Cohen--Macaulay, Lemma~\ref{lem:family-dimension}
gives
\[
\grade_{\RR}(\mathfrak b,\RR)
=\htop_{\RR}\mathfrak M=n+1>c.
\]
Lemma~\ref{lem:propagation-grade} and
Theorem~\ref{thm:critical-propagation} give the conclusion.
\end{proof}

\subsection{Reflexivity and height-one determination}\label{subsec:reflexivity-height-one}

Let $A$ be a Noetherian ring and $L$ a finitely generated $A$-module. We say that $L$ satisfies Serre's condition $(S_2)$ if
$\depth_{A_{\pp}}L_{\pp}\ge\min\{2,\dim_{A_{\pp}}L_{\pp}\}$ for any
$\pp\in\operatorname{Supp}_A L$. If $A$ is a domain, set
$L^*=\Hom_A(L,A)$ and $L^{**}=\Hom_A(L^*,A)$. The module $L$ is said to be
\emph{reflexive} if the natural map $L\to L^{**}$ is an isomorphism.
Recall also that, for a nonzero finitely generated module $L$ over a domain $A$,
torsion-freeness is equivalent to $\operatorname{Ass}_A L=\{(0)\}$.
We use the following standard facts.

\begin{lemma}
	\label{lem:reflexive-height-one}
	Let $A$ be a Noetherian normal domain and $F=\Frac(A)$.
	\begin{enumerate}[label=\textup{(\arabic*)}]
		\item A finitely generated $A$-module is reflexive if and only if it is torsion-free
		and satisfies $(S_2)$, see
		\cite[Proposition 1.4.1]{BrunsHerzogCM}.
		\item If $L$ is a finitely generated reflexive $A$-module, then inside
		$L\otimes_A F$ one has
		\[
		L=\bigcap_{\pp\in \Spec A \text{ with }\htop_A\pp=1}L_{\pp},
		\]
		see \cite[Proposition~1.7 and the discussion following
		it]{VasconcelosReflexive}.
	\end{enumerate}
\end{lemma}
\begin{proposition}	\label{prop:critical-reflexive}
	Assume that $\RR$ is Cohen--Macaulay and that $\FF$ is a normal domain. Then $M_c$ is a nonzero  finitely generated  reflexive $\FF$-module. Consequently, setting $K=\Frac(\FF)$, one has
	\[
	M_c=\bigcap_{\qq\in\Spec\FF\text{ with }\htop_{\FF}\qq=1}(M_c)_{\qq}
	\]
inside $M_c\otimes_{\FF}K$.
\end{proposition}

\begin{proof}
By Theorem \ref{thm:critical-grade}, $M_c$ is a nonzero  finitely generated $\FF$-module. Since $\RR$ is Cohen--Macaulay, one has $c=g$. For any
$\qq\in\Spec\FF$, since $\FF$ is a finitely generated $\kk$-algebra domain, the dimension formula
\cite[(14.H), Corollary~3(1), p.~92]{MatsumuraCA} shows
$\dim(\FF/\qq)+\htop_{\FF}\qq=\dim\FF$. Together with
\eqref{eq:family-height-dimension}, this yields
\[
\depth\RR_{\widetilde\qq}
=
\htop_{\RR}\widetilde\qq
=
g+\htop_{\FF}\qq
=
c+\htop_{\FF}\qq.
\]

If $\qq\in\operatorname{Ass}_{\FF}M_c$, then Lemma \ref{lem:critical-associated-primes} yields $\depth\RR_{\widetilde\qq}=c$. Hence $\htop_{\FF}\qq=0$. Since $\FF$ is a domain, one has $\qq=(0)$. Thus $\operatorname{Ass}_{\FF}M_c=\{(0)\}$, so $M_c$ is torsion-free.

Now fix $\qq\in\Spec\FF$. Using the same regular sequence reduction as in the proof of Lemma \ref{lem:critical-associated-primes}, we obtain a local ring $C$ such that
\[
(M_c)_{\qq}\cong\Hom_C(\FF_{\qq},C) \quad \text{and} \quad \depth C=\depth\RR_{\widetilde\qq}-c=\htop_{\FF}\qq.
\]
Since $\Hom_C(\FF_{\qq},C)$ is annihilated by $\ker(C\twoheadrightarrow\FF_{\qq})$, it has a natural $\FF_{\qq}$-module structure. Since $\FF_{\qq}$ is a quotient of $C$,  the depth of $(M_c)_{\qq}$ over $C$ coincides with its depth over $\FF_{\qq}$. Therefore, by \cite[Exercise~1.4.19]{BrunsHerzogCM},
\[
\depth_{\FF_{\qq}}(M_c)_{\qq}=\depth_C\Hom_C(\FF_{\qq},C)\ge\min\{2,\depth C\}=\min\{2,\htop_{\FF}\qq\}.
\]
Since $\dim_{\FF_{\qq}}(M_c)_{\qq}\le\dim\FF_{\qq}=\htop_{\FF}\qq$, one has that $M_c$ satisfies $(S_2)$. Hence $M_c$ is reflexive by Lemma \ref{lem:reflexive-height-one}\textup{(1)}, and the intersection formula follows from Lemma \ref{lem:reflexive-height-one}\textup{(2)}.
\end{proof}

\begin{remark}\label{rem:critical-reflexive-weaker}
The Cohen--Macaulay hypothesis for the stabilization assertion
$\dstab(\II)=\tau(\II)=\sigma(\II)$ in
Corollary~\ref{cor:normal-threshold}, and for
Proposition~\ref{prop:critical-reflexive}, can be replaced by the
following local depth condition:
\[
\depth\RR_{\widetilde\qq}-c
\ge\min\{2,\htop_{\FF}\qq\}
\qquad\text{for all }\qq\in\Spec\FF.
\]
For the stabilization assertion, it suffices that $\FF$ is a domain
and that this condition holds. The numerical depth formula in
Corollary~\ref{cor:normal-threshold} also follows if $c=g$.
For Proposition~\ref{prop:critical-reflexive}, it suffices that
$\FF$ is a normal domain and that this condition holds.
\end{remark}

\section{Critical Cohomological Socle Module for Complete Multipartite Graphs}\label{sec5}
\label{sec:multipartite-critical}
In this section, we apply the preceding theory to the ordinary power
families of binomial edge ideals of complete multipartite graphs.
We first show that the Rees algebras of these families are
Cohen--Macaulay and that their special fiber rings are normal.
We then explicitly describe the critical modules for graphs with
at least three parts.

\subsection{Notation and gradings}\label{subsec:multipartite-notation}
Throughout Sections~\ref{sec5} and~\ref{sec6}, we assume that $S=\kk[x_i,y_i\mid i\in[N]]$ is a polynomial ring in $2N$ variables over a field $\kk$, and that $\mm$ is its unique maximal  homogeneous ideal. For all $1\le i,j\le N$, set $f_{ij}=x_i y_j-x_j y_i$; then $f_{ji}=-f_{ij}$ and $f_{ii}=0$.

Let $G$ be a simple graph on $[N]$ with edge set $E(G)$. Its binomial
edge ideal is
\[
J_G=(f_{ij}\mid \{i,j\}\in E(G))\subseteq S.
\]
We also define the $\kk$-algebras
\[
\mathcal B_G:=\kk[f_{ij}\mid \{i,j\}\in E(G)]
\quad\text{and}\quad
\mathscr C_G:=\kk[f_{ij}T\mid \{i,j\}\in E(G)].
\]
The algebra $\mathcal B_G$ is precisely the \emph{binomial edge ring}
of $G$~\cite{HigashitaniBinomialEdgeRings}.

Recall from the introduction that $\RR_G=\RR(J_G)$ and
$\FF_G=\FF(J_G)$. Set $\aa_G:=\mm\RR_G$, so that
$\FF_G=\RR_G/\aa_G$. The definition of the Rees algebra gives
$\RR_G=S[\mathscr C_G]$, and we have $\kk$-algebra isomorphisms
\[
\FF_G\cong\mathscr C_G\cong\mathcal B_G.
\tag{$\star$}\label{star}
\]

In \eqref{star}, the first isomorphism is given by the restriction of
the quotient map $\RR_G\twoheadrightarrow\FF_G$ to $\mathscr C_G$
(see \cite[Remark~3.2(c)]{BrunsConcaLinear}), and the second by
evaluation at $T=1$. The injectivity of the restriction gives
$\mathscr C_G\cap\aa_G=0$.

The binomial edge ring of the complete graph $K_N$ on $[N]$ is
\[
\mathcal B_{K_N}=\kk[f_{ij}\mid 1\le i<j\le N]\subseteq S.
\]
This is the \emph{Pl\"ucker algebra} of the generic $2\times N$ matrix
\[
X=\begin{pmatrix}
x_1&\cdots&x_N\\
y_1&\cdots&y_N
\end{pmatrix}
\]
(see \cite[Section~4.B]{BrunsVetterDeterminantal}).
We denote it by $\mathcal A$.

We equip $S[T]$ with the $\mathbb Z_{\ge0}\times\mathbb Z^N$-grading
defined by
\[
\deg T=(1,\mathbf 0)
\quad\text{and}\quad
\deg x_i=\deg y_i=(0,\mathbf e_i)\quad(i\in[N]),
\]
where $\mathbf e_i$ is the $i$-th standard basis vector of $\mathbb Z^N$.
For a homogeneous element $pT^d$ of degree $(d,\boldsymbol\alpha)$,
$d$ is the Rees degree and $\boldsymbol\alpha$ is the multidegree of
$p$ in the $\mathbb Z^N$-grading of $S$ given by the second coordinate.
The grading on $S[T]$ restricts to $\RR_G$ and $\mathscr C_G$
and induces a grading on the quotient $\FF_G$.

We give $\mathcal B_G$ the grading induced by the isomorphism
$\FF_G\cong\mathcal B_G$ in \eqref{star}. This isomorphism sends
$\overline{f_{ij}T}$ to $f_{ij}$, so
\[
\deg f_{ij}=(1,\mathbf e_i+\mathbf e_j)
\qquad(\{i,j\}\in E(G)).
\]
Taking $G=K_N$ gives the grading on $\mathcal A=\mathcal B_{K_N}$.
The inclusion $\mathcal B_G\subseteq\mathcal A$ preserves the degrees
of the generators. Thus we identify $\FF_G$ with $\mathcal B_G$ via
\eqref{star} and regard $\FF_G$ as a
$\mathbb Z_{\ge0}\times\mathbb Z^N$-graded subalgebra of $\mathcal A$.

For $d\ge0$ and $\boldsymbol\alpha\in\mathbb Z^N$, we write $\mathcal A_{d,\boldsymbol\alpha}$ and $(\FF_G)_{d,\boldsymbol\alpha}$ for the corresponding graded components, and set $|\boldsymbol\alpha|=\sum_{i=1}^N\alpha_i$. These components vanish unless $\boldsymbol\alpha\in\mathbb Z_{\ge0}^N$ and $|\boldsymbol\alpha|=2d$.

\subsection{Rees algebras and special fiber rings}\label{subsec:5.1}

Throughout the rest of this section and Section~\ref{sec6}, let
$G=K_{n_1,\ldots,n_r}$ be a complete multipartite graph on $[N]$ with
parts $V_1,\ldots,V_r$, where $r\ge2$ and $n_i=|V_i|$. We order the parts
so that $n_1\ge\cdots\ge n_r$ and set $s=|\{i\mid n_i\ge2\}|$.
Thus $V_1,\ldots,V_s$ are precisely the nonsingleton parts.
For $W\subseteq[N]$, set $P_W:=(x_i,y_i\mid i\in W)$.
For $1\le k\le r$, write $\overline{V_k}=[N]\setminus V_k$.

\begin{lemma}\label{lem:graded-variable-powers}
Let $N\geq 1$ and $W\subseteq[N]$, and let $I\subseteq S$ be a $\mathbb Z^N$-homogeneous ideal. For any $t\ge1$ and  $\boldsymbol\alpha\in\mathbb Z^N$, we have
\[
(I\cap P_W^t)_{\boldsymbol\alpha}=
\begin{cases}
I_{\boldsymbol\alpha},& \text{if } \sum_{i\in W}\alpha_i\ge t,\\
0,&\text{otherwise}.
\end{cases}
\]
Moreover, for any monomial order $<$ on $S$,
\[
\operatorname{in}_{<}(I\cap P_W^t)=\operatorname{in}_{<}(I)\cap P_W^t.
\]
\end{lemma}

\begin{proof}
Fix $t\geq 1$ and a multidegree $\boldsymbol\alpha\in\mathbb Z^N$. A monomial of multidegree $\boldsymbol\alpha$ belongs to $P_W^t$ if and only if $\sum_{i\in W}\alpha_i\ge t$, since this sum is  exactly the total degree of the monomial in the variables $x_i,y_i$ with $i\in W$. Therefore, $(P_W^t)_{\boldsymbol\alpha}=S_{\boldsymbol\alpha}$ when
$\sum_{i\in W}\alpha_i\ge t$ and is zero otherwise. Consequently, the first assertion is true.
	
For the second assertion, the inclusion $\subseteq$ is immediate. Conversely, let $u\in\operatorname{in}_{<}(I)\cap P_W^t$ be a monomial. Since $I$ is multigraded, there exists a multihomogeneous $f\in I$ with leading monomial $u$. As $u\in P_W^t$, every monomial of $f$ belongs to $P_W^t$. Thus $f\in I\cap P_W^t$, which proves the reverse inclusion.
\end{proof}

\medskip

For a radical ideal $I\subseteq S$ and $t\ge1$, the $t$-th symbolic
power of $I$ is
\[
I^{(t)}=\bigcap_{\mathfrak p\in\operatorname{Min}(I)}
\bigl(I^tS_{\mathfrak p}\cap S\bigr).
\]
We set $I^{(0)}=S$. By \cite[Lemma~2.2, Proposition~4.2, and
Theorem~4.3]{Ohtani}, for every $t\ge1$,
\[
J_G^t=J_G^{(t)}=J_{K_N}^t\cap\big(\bigcap_{k=1}^{s}P_{\overline{V_k}}^t\big).	\tag{\S} \label{eq:multipartite-power-decomposition}
\]
Applying the above lemma to this formula, we can establish a relation between the multigraded components of $\FF_G$ and those of $\mathcal A$.

\begin{proposition}\label{prop:partitioned-plucker-components}
For any $d\ge0$ and $\boldsymbol\alpha\in\mathbb Z^N$,
\[
(\FF_G)_{d,\boldsymbol\alpha}=
	\begin{cases}
		\mathcal A_{d,\boldsymbol\alpha},
		&\text{if }c_k(\boldsymbol\alpha)\le d
		\text{ for all }1\le k\le r,\\
		0,&\text{otherwise},
	\end{cases}
	\]
where $c_k(\boldsymbol\alpha)=\sum_{i\in V_k}\alpha_i$ for $k=1,2,\ldots,r$.
\end{proposition}

\begin{proof}
Under the gradings and identifications of
Subsection~\ref{subsec:multipartite-notation}, it suffices to consider
$\boldsymbol\alpha\in\mathbb Z_{\ge0}^N$ with $|\boldsymbol\alpha|=2d$.
Since $J_G$ and $J_{K_N}$ are generated by quadrics, in these degrees
we have
\[
(\FF_G)_{d,\boldsymbol\alpha}=(J_G^d)_{\boldsymbol\alpha},
\qquad
\mathcal A_{d,\boldsymbol\alpha}=(J_{K_N}^d)_{\boldsymbol\alpha},
\]
where the components on the right are taken in the $\mathbb Z^N$-grading
of $S$. If $d=0$, then $\boldsymbol\alpha=\mathbf 0$ and both components
are $\kk$, so the formula holds. Assume $d\ge1$.

If $V_k$ is a singleton part, each generator $f_{ij}$ of $J_{K_N}$ has
at least one index in $\overline{V_k}$, so $J_{K_N}\subseteq P_{\overline{V_k}}$.
Thus $J_{K_N}^d\subseteq P_{\overline{V_k}}^d$ for each singleton part,
and \eqref{eq:multipartite-power-decomposition} gives
\[
J_G^d=J_{K_N}^d\cap\bigcap_{k=1}^r P_{\overline{V_k}}^d.
\]

Since $\sum_{i\in\overline{V_k}}\alpha_i=2d-c_k(\boldsymbol\alpha)$,
the condition $\sum_{i\in\overline{V_k}}\alpha_i\ge d$ in
Lemma~\ref{lem:graded-variable-powers} is equivalent to
$c_k(\boldsymbol\alpha)\le d$. Applying the lemma successively to the intersection, we see that
$(J_G^d)_{\boldsymbol\alpha}$ equals
$(J_{K_N}^d)_{\boldsymbol\alpha}$ if this condition holds for every $k$
and is zero otherwise.
\end{proof}

\medskip
\begin{lemma}\label{lem:multipartite-CM-input}
Let $<$ be the lexicographical order on $S$ induced by $x_1>\cdots>x_N>y_1>\cdots>y_N$. Then, for any $t\ge1$,
	\[
	\operatorname{in}_{<}(J_G^t) = (\operatorname{in}_{<}(J_G))^{(t)}.
	\]
In particular, $\RR_G$ is a normal Cohen--Macaulay domain and $\FF_G$ is a normal domain.
\end{lemma}
\begin{proof}
	For every $t\ge1$, applying Lemma~\ref{lem:graded-variable-powers}
	repeatedly to \eqref{eq:multipartite-power-decomposition} gives
	\[
	\operatorname{in}_{<}(J_G^t)
	=\operatorname{in}_{<}(J_{K_N}^t)
	\cap\bigcap_{k=1}^s P_{\overline{V_k}}^t.
	\]
The ideal $J_{K_N}$ is generated by the maximal minors of the
generic $2\times N$ matrix with rows $(x_1,\ldots,x_N)$ and
$(y_1,\ldots,y_N)$. For each $i<j$, the leading monomial of
$f_{ij}$ with respect to $<$ is $x_i y_j$. Since $J_{K_N}^t=J_{K_N}^{(t)}$
	by \eqref{eq:multipartite-power-decomposition} applied to $K_N$,
	\cite[Lemma~6.3.1(a)]{2022bcrv} gives
	\[
	\operatorname{in}_{<}(J_{K_N}^t)
	=\bigcap_{\pp\in\operatorname{Min}(\operatorname{in}_{<}(J_{K_N}))}
	\pp^t.
	\]
	
For $t=1$, the two formulas express $\operatorname{in}_{<}(J_G)$
as an intersection of primes generated by variables. Its minimal primes are precisely the inclusion-minimal primes
in this decomposition.
Since taking powers preserves inclusions and these minimal primes
have primary powers, we obtain, for every $t\ge1$,
\[
\operatorname{in}_{<}(J_G^t)
=\bigcap_{\pp\in\operatorname{Min}(\operatorname{in}_{<}(J_G))}
\pp^t
=(\operatorname{in}_{<}(J_G))^{(t)}.
\]
	
	Let $<'$ be the lexicographical order on $S[T]$ induced by
	$T>x_1>\cdots>x_N>y_1>\cdots>y_N$. Since $<'$ compares the exponent
	of $T$ first, the decomposition $\RR_G=\bigoplus_{t\ge0}J_G^tT^t$
	gives
	\[
	\operatorname{in}_{<'}(\RR_G)
	=\bigoplus_{t\ge0}\operatorname{in}_{<}(J_G^t)T^t
	=\bigoplus_{t\ge0}(\operatorname{in}_{<}(J_G))^{(t)}T^t.
	\]
This is the symbolic Rees algebra of the squarefree monomial
ideal $\operatorname{in}_{<}(J_G)$. It is finitely generated,
normal, and Cohen--Macaulay by
\cite[Theorem~4.2]{HerzogHibiTrungVertexCover}. It follows from \cite[Corollary~6.1.8]{2022bcrv} that the subalgebra
$\RR_G$ of $S[T]$ is a normal Cohen--Macaulay domain.
	
Finally, $\FF_G$ is a graded algebra retract of $\RR_G$ by
\cite[Remark~3.2(c)]{BrunsConcaLinear}. Thus $\FF_G$ is a
domain, and its normality follows from
\cite[Proposition~3.1]{2014en}.
\end{proof}

\begin{remark}\label{rem:multipartite-rees-normality}
The normality of $\RR_G$ and $\FF_G$ can also be deduced
directly from~\eqref{eq:multipartite-power-decomposition}.
Since $J_G$ is radical, each $J_G^{(t)}$ is an intersection of
integrally closed symbolic powers of prime ideals in the regular
ring $S$. Hence
\[
J_G^t\subseteq\overline{J_G^t}\subseteq J_G^{(t)}=J_G^t
\qquad(t\ge1).
\]
Thus $J_G$ is a normal ideal, and hence $\RR_G$ is normal.
Since $\FF_G$ is a graded algebra retract of $\RR_G$,
it is normal as well.
The essential additional conclusion of
Lemma~\ref{lem:multipartite-CM-input} is the
Cohen--Macaulayness of $\RR_G$, which is crucial
for applying our general results on depth stabilization
and critical Betti numbers.
This naturally raises the problem of characterizing
graphs whose binomial edge ideals have
Cohen--Macaulay Rees algebras.
\end{remark}

\medskip
To study the critical module of $\{J_G^t\}_{t\geq 0}$, we need a more precise description of the special fiber ring, including its fraction field and dimension, as well as the grade of $\aa_G$ in $\RR_G$. The following proposition collects these properties.

\begin{proposition}\label{prop:multipartite-fiber-structure}
Let  $r\ge3$. Then the following statements  hold.
\begin{enumerate}[label=\textup{(\arabic*)}]
\item  $\Frac(\FF_G)=\Frac(\mathcal A)$. Moreover, every $f_{ij}T$ is a quotient of nonzero homogeneous elements of $\mathscr C_G$ and is a unit in $(\RR_G)_{\aa_G}$ for all $1\leq i<j\leq N$;
\item $\dim\FF_G=2N-3$;
\item $\grade_{\RR_G}(\aa_G,\RR_G)=\htop_{\RR_G}\aa_G=4$.
\end{enumerate}
\end{proposition}

\begin{proof}
(1) Fix $1\le i<j\le N$. If $\{i,j\}\in E(G)$, then $f_{ij}T$
is a nonzero homogeneous element of $\mathscr C_G$.
Otherwise, $i$ and $j$ lie in the same part $V_h$. Since $r\ge3$,
choose vertices $k,\ell$ in two distinct parts other than $V_h$.
The Pl\"ucker relation gives
\[
f_{ij}T=
\frac{(f_{ik}T)(f_{j\ell}T)-(f_{i\ell}T)(f_{jk}T)}
{f_{k\ell}T}.
\]
All five minors on the right correspond to edges of $G$, and
the numerator equals $f_{ij}f_{k\ell}T^2\ne0$. Thus, in either
case, $f_{ij}T$ is a quotient of nonzero homogeneous
elements of $\mathscr C_G$. Since $\mathscr C_G\cap\aa_G=0$,
each such quotient is a unit in $(\RR_G)_{\aa_G}$.

The preceding argument shows that $f_{ij}T\in\Frac(\mathscr C_G)$
for all $i<j$. The evaluation isomorphism
$\mathscr C_G\xrightarrow{\sim}\mathcal B_G$ in \eqref{star}
extends to the fraction fields. Evaluating the above quotients
at $T=1$ gives $f_{ij}\in\Frac(\mathcal B_G)$ for all $i<j$.
Thus $\mathcal A\subseteq\Frac(\FF_G)$ under the identification
of $\FF_G$ with $\mathcal B_G$. Together with
$\FF_G\subseteq\mathcal A$, this yields
$\Frac(\FF_G)=\Frac(\mathcal A)$.

(2) Since $\FF_G$ and $\mathcal A$ are finitely generated $\kk$-algebra domains with the same fraction field, they have the same dimension by \cite[(14.G), Corollary~1, p.~91]{MatsumuraCA}. Hence, by \cite[Corollary (5.12)(b)]{BrunsVetterDeterminantal}, $\dim\FF_G=\dim\mathcal A=2N-3$.

(3) By Lemma~\ref{lem:family-dimension} and \textup{(2)}, we have
\[
\htop_{\RR_G}\aa_G=2N+1-\dim\FF_G=4.
\]
Since $\RR_G$ is Cohen--Macaulay by Lemma~\ref{lem:multipartite-CM-input},
it follows that $\grade_{\RR_G}(\aa_G,\RR_G)=\htop_{\RR_G}\aa_G$.
\end{proof}

\subsection{Identification of the critical module with a fractional ideal}

From now on, assume that $r\ge3$. By Proposition~\ref{prop:multipartite-fiber-structure}, we have $\grade_{\RR_G}(\aa_G,\RR_G)=4<2N$. Then the critical module of $\{J_G^t\}_{t\geq 0}$ is
$M_G:=\Ext^4_{\RR_G}(\FF_G,\RR_G)$.  We next characterize the critical module $M_G$ and the index $\dstab(J_G)$ more explicitly. To this end, we first construct a fractional ideal of $\FF_G$.

\medskip
Let $K:=\Frac(\FF_G)$. By Proposition~\ref{prop:multipartite-fiber-structure}\textup{(1)}, $K=\Frac(\mathcal A)$.
For each $d\geq 0$, let
\[
\mathcal A_d
=\bigoplus_{\boldsymbol\alpha\in\mathbb Z^N}
\mathcal A_{d,\boldsymbol\alpha}
\]
denote the component of $\mathcal A$ of Rees degree $d$. In particular, $\mathcal A_2$ is the $\kk$-vector space spanned by all products $f_{ij}f_{uv}$ with $1\leq i<j\leq N$ and $1\leq u<v\leq N$. Since $\mathcal A_2\subseteq K$, the $\FF_G$-module $\mathcal A_2\FF_G$ is a nonzero finitely generated graded fractional ideal of $\FF_G$. Let $D_G$ be the inverse ideal of $\mathcal A_2\FF_G$, i.e.,
\[
D_G=(\FF_G:_K\mathcal A_2\FF_G)=\{a\in K:a\mathcal A_2\FF_G\subseteq\FF_G\}.
\]
Then $D_G$ is also a nonzero fractional ideal of $\FF_G$. By \cite[Section~4.F]{2009bg}, multiplication identifies $D_G$ with
the dual module $\Hom_{\FF_G}(\mathcal A_2\FF_G,\FF_G)$.
We equip $D_G$ with the induced $\mathbb Z\times\mathbb Z^N$-grading.

For a nonzero graded $\FF_G$-module $L$, write
$\indeg L=\inf\{t\in\mathbb Z:L_t\ne0\}$,
where $t$ denotes the Rees degree.

\begin{theorem}\label{thm:multipartite-reflexive-ideal}
There are $\mathbb Z\times\mathbb Z^N$-graded $\FF_G$-module isomorphisms
\[
\CSoc^4(\{J_G^t\}_{t\ge0})\cong M_G\cong D_G(-2),
\]
where the shift $(-2)$ affects only the Rees degree. Moreover,
\[
\dstab(J_G)=\tau(J_G)=\sigma(J_G)=2+\indeg D_G.
\]
In particular, the depth function $t\mapsto\depth J_G^t$ stabilizes at its critical depth $4$.
\end{theorem}

\begin{proof}
By Lemma \ref{lem:multipartite-CM-input} and Proposition \ref{prop:multipartite-fiber-structure}\textup{(3)}, $\RR_G$ is Cohen--Macaulay, $\FF_G$ is a normal domain, and $\grade_{\RR_G}(\aa_G,\RR_G)=\htop_{\RR_G}\aa_G=4$. Thus $M_G$ is reflexive by Proposition \ref{prop:critical-reflexive}, and Theorem \ref{thm:critical-grade} implies the first graded isomorphism. Moreover, the same theorem shows that $M_G$ has no negative Rees degrees and that $(M_G)_0\cong\Soc H^4_{\mm}(S)=0$ since $4<2N$. Hence
$\sigma(J_G)=\indeg M_G$, and Corollary \ref{cor:normal-threshold} yields
\[
\dstab(J_G)=\tau(J_G)=\sigma(J_G).
\]
Therefore, it remains only to establish the $\mathbb Z\times\mathbb Z^N$-graded isomorphism $M_G\cong D_G(-2)$. We divide the proof into the following three steps.

\medskip
\noindent\textbf{Step 1.}
Let $\pp\in\Spec\FF_G$ have height at most one, and let
$\widetilde\pp$ be its inverse image under
$\RR_G\twoheadrightarrow\FF_G$.
If $\pp=(0)$, then $(\FF_G)_{\pp}=K$, and we may choose any
$1\le i<j\le N$. If $\htop_{\FF_G}\pp=1$, then $(\FF_G)_{\pp}$
is a discrete valuation ring by the normality of $\FF_G$, and we
choose $i<j$ so that $f_{ij}$ has minimum $\pp$-valuation among
the minors $f_{uv}$ with $u<v$. In either case,
$f_{uv}/f_{ij}\in(\FF_G)_{\pp}$ for all $1\le u<v\le N$.

Via the isomorphism $\mathscr C_G\cong\FF_G$ in \eqref{star},
the inclusion $\mathscr C_G\subseteq\RR_G$ induces an embedding
$(\FF_G)_{\pp}\hookrightarrow(\RR_G)_{\widetilde\pp}$.
Under this embedding, $f_{uv}/f_{ij}$ corresponds to
$(f_{uv}T)/(f_{ij}T)$ by
Proposition~\ref{prop:multipartite-fiber-structure}\textup{(1)}.
For every $\ell\in[N]$, we have
\begin{equation*}
	\tag{$\dag\dag$}
	\label{eq:column-identities}
	\binom{x_\ell}{y_\ell}
	=\frac{f_{\ell j}T}{f_{ij}T}\binom{x_i}{y_i}
	+\frac{f_{i\ell}T}{f_{ij}T}\binom{x_j}{y_j}.
\end{equation*}
The coefficients lie in $(\RR_G)_{\widetilde\pp}$, so
\[
\aa_G(\RR_G)_{\widetilde\pp}
=(x_i,y_i,x_j,y_j)(\RR_G)_{\widetilde\pp}.
\]
By Proposition~\ref{prop:multipartite-fiber-structure}\textup{(3)},
the prime $\aa_G$ has height four. Since
$\aa_G\subseteq\widetilde\pp$, its extension to
$(\RR_G)_{\widetilde\pp}$ also has height four.
As $(\RR_G)_{\widetilde\pp}$ is Cohen--Macaulay,
$x_i,y_i,x_j,y_j$ form a regular sequence.

\medskip
\noindent\textbf{Step 2.}
Let $W=(M_G)_{(0)}=M_G\otimes_{\FF_G}K$.
We construct a nonzero element $\eta\in W$ and show that
$M_G=D_G\eta$ inside $W$.

Set $E=\aa_G/\aa_G^2$. For each $\pp\in\Spec\FF_G$ with
$\htop_{\FF_G}\pp\leq 1$, choose $1\leq i<j\leq N$ as in Step~1
for this $\pp$, so that $x_i,y_i,x_j,y_j$ form a regular sequence
generating $\aa_G(\RR_G)_{\widetilde\pp}$. Under the natural identification
\[
E_{\pp}\cong
\frac{\aa_G(\RR_G)_{\widetilde\pp}}
{\bigl(\aa_G(\RR_G)_{\widetilde\pp}\bigr)^2},
\]
the images of $x_i,y_i,x_j,y_j$ form a basis of $E_{\pp}$ over
$(\FF_G)_{\pp}$ by \cite[Exercise~17.12(a)]{EisenbudCA}.
We have canonical isomorphisms
\begin{equation*}
	\tag{$\ddag\ddag$}
	\label{eq:multipartite-local-ext}
	\begin{aligned}
		(M_G)_{\pp}
		&\cong
		\Ext^4_{(\RR_G)_{\widetilde\pp}}\left(
		\frac{(\RR_G)_{\widetilde\pp}}{\aa_G(\RR_G)_{\widetilde\pp}},
		(\RR_G)_{\widetilde\pp}\right)\\
		&\cong
		\Hom_{(\FF_G)_{\pp}}\left(
		\bigwedge\nolimits^4_{(\FF_G)_{\pp}}E_{\pp},(\FF_G)_{\pp}
		\right).
	\end{aligned}
\end{equation*}
The first isomorphism comes from localization of Ext, and the second
follows from \cite[Lemma~2.16]{MandalZinna}. Both are compatible with
further localization.

Specializing \eqref{eq:multipartite-local-ext} to $\pp=(0)$ gives
\[
W\cong\Hom_K\left(\bigwedge\nolimits_K^4 E_{(0)},K\right).
\]
For each $\ell\in[N]$, let $\bar x_\ell,\bar y_\ell$ denote the images
of $x_\ell,y_\ell$ in $E_{(0)}$. Step~1 allows any pair
$1\leq i<j\leq N$ when $\pp=(0)$, so for each such pair,
\[
\omega_{ij}:=\bar x_i\wedge\bar y_i\wedge\bar x_j\wedge\bar y_j
\]
is a basis element of $\bigwedge_K^4 E_{(0)}$. Under the above
isomorphism, let $\lambda_{ij}\in W$ correspond to the unique
$K$-linear map sending $\omega_{ij}$ to $1$.

For any two pairs $1\leq i<j\leq N$ and $1\leq u<v\leq N$,
reducing \eqref{eq:column-identities} in $(\RR_G)_{\aa_G}$ modulo
$\aa_G^2(\RR_G)_{\aa_G}$ gives
\[
(\bar x_u,\bar y_u,\bar x_v,\bar y_v)
=(\bar x_i,\bar y_i,\bar x_j,\bar y_j)P,
\qquad
P=\frac{1}{f_{ij}}
\begin{pmatrix}
	f_{uj}&0&f_{vj}&0\\
	0&f_{uj}&0&f_{vj}\\
	f_{iu}&0&f_{iv}&0\\
	0&f_{iu}&0&f_{iv}
\end{pmatrix}.
\]
Computing the determinant and applying the Pl\"ucker relation gives
\[
\det P
=\left(\frac{f_{uj}f_{iv}-f_{vj}f_{iu}}{f_{ij}^2}\right)^2
=\left(\frac{f_{uv}}{f_{ij}}\right)^2.
\]
By \cite[Corollary~A2.3(e)]{EisenbudCA} and duality, we obtain
\[
\omega_{uv}=\left(\frac{f_{uv}}{f_{ij}}\right)^2\omega_{ij},
\qquad
\lambda_{uv}=\left(\frac{f_{ij}}{f_{uv}}\right)^2\lambda_{ij}.
\]
Thus $\eta:=f_{ij}^2\lambda_{ij}$ is a nonzero element of $W$
and is independent of the chosen pair $(i,j)$.

Now let $\pp\in\Spec\FF_G$ have height one, and choose $i<j$ as in
Step~1 so that $f_{ij}$ has minimum $\pp$-valuation.
Then $E_{\pp}$ is free of rank four over $(\FF_G)_{\pp}$, and
\eqref{eq:multipartite-local-ext} shows that $(M_G)_{\pp}$ is free
of rank one over the same ring. Since both modules are free,
further localization gives natural embeddings
\[
E_{\pp}\hookrightarrow E_{(0)},
\qquad
(M_G)_{\pp}\hookrightarrow W.
\]
We identify $E_{\pp}$ and $(M_G)_{\pp}$ with their images in
$E_{(0)}$ and $W$, respectively. We continue to write
$\bar x_\ell,\bar y_\ell$ for the images of $x_\ell,y_\ell$ in
$E_{\pp}$. For the chosen pair $i<j$, the elements
$\bar x_i,\bar y_i,\bar x_j,\bar y_j$ form a basis of $E_{\pp}$
over $(\FF_G)_{\pp}$. Taking their exterior product gives
\[
\bigwedge\nolimits^4_{(\FF_G)_{\pp}}E_{\pp}
=(\FF_G)_{\pp}\omega_{ij}
\quad\text{inside }\bigwedge\nolimits_K^4 E_{(0)}.
\]

By compatibility of \eqref{eq:multipartite-local-ext} with further
localization, the dual basis element over $(\FF_G)_{\pp}$ sending
$\omega_{ij}$ to $1$ corresponds to $\lambda_{ij}$ in $W$. Hence
\[
(M_G)_{\pp}=(\FF_G)_{\pp}\lambda_{ij}\quad\text{inside }W.
\]

On the other hand, since $f_{uv}/f_{ij}\in(\FF_G)_{\pp}$ for all $1\leq u<v\leq N$ and $\mathcal A_2$ is spanned by products of two minors,
the identity $f_{uv}f_{k\ell} =f_{ij}^2(f_{uv}/f_{ij})(f_{k\ell}/f_{ij})$ implies that
$\mathcal A_2(\FF_G)_{\pp}\subseteq f_{ij}^2(\FF_G)_{\pp}$. As $f_{ij}^2\in\mathcal A_2$, we obtain
$\mathcal A_2(\FF_G)_{\pp}=f_{ij}^2(\FF_G)_{\pp}$.
Since $\eta=f_{ij}^2\lambda_{ij}$, the local computations give
\[
(M_G)_{\pp}
=f_{ij}^{-2}(\FF_G)_{\pp}\eta
=\{a\eta\mid a\in K,\ a\mathcal A_2\subseteq(\FF_G)_{\pp}\}.
\]
Applying Lemma~\ref{lem:reflexive-height-one}\textup{(2)} to
$M_G$ and to $\FF_G$ as a free module over itself, we obtain
\[
\begin{aligned}
	M_G
	&=\bigcap_{\htop_{\FF_G}\pp=1}(M_G)_{\pp}\\
	&=\left\{a\eta\ \middle|\ a\in K,\
	a\mathcal A_2\subseteq
	\bigcap_{\htop_{\FF_G}\pp=1}(\FF_G)_{\pp}\right\}\\
	&=\{a\eta\mid a\in K,\ a\mathcal A_2\subseteq\FF_G\}
	=D_G\eta.
\end{aligned}
\]
\medskip
\noindent\textbf{Step 3.}
Let $\mathcal H$ be the set of nonzero homogeneous elements of
$\mathscr C_G$ for the $\mathbb Z_{\ge0}\times\mathbb Z^N$-grading.
We use the same notation for its image in $\FF_G$ under \eqref{star}.
The localizations $\mathcal H^{-1}\RR_G$ and $\mathcal H^{-1}M_G$
inherit $\mathbb Z\times\mathbb Z^N$-gradings, where
$\deg(\ell/u)=\deg\ell-\deg u$ for homogeneous fractions.
Via \eqref{star}, we identify $\mathcal H^{-1}\FF_G$ with the
subalgebra $\mathcal H^{-1}\mathscr C_G$ of $\mathcal H^{-1}\RR_G$.
Fix $1\le i<j\le N$. By Proposition~\ref{prop:multipartite-fiber-structure}\textup{(1)},
each $f_{uv}T$ with $u<v$ is a quotient of elements of $\mathcal H$
and hence a unit in this subalgebra. Since $\RR_G=S[\mathscr C_G]$,
\eqref{eq:column-identities} gives
\[
\mathcal H^{-1}\RR_G =(\mathcal H^{-1}\FF_G)[x_i,y_i,x_j,y_j].
\]
Since localization preserves fraction fields, the transcendence
degree of $\Frac(\mathcal H^{-1}\RR_G)$ over $K$ is
$\dim\RR_G-\dim\FF_G=4$.
Hence $x_i,y_i,x_j,y_j$ are algebraically independent over $K$,
and the displayed algebra is a polynomial ring in these four elements.
Consequently, they form a homogeneous regular sequence generating
$\aa_G\mathcal H^{-1}\RR_G$.

Since $M_G$ is torsion-free, localization of $M_G\hookrightarrow W$
gives $\mathcal H^{-1}M_G\hookrightarrow W$.
By localization of $\Ext$ and the graded Koszul resolution, we have
a canonical graded isomorphism
\[
\mathcal H^{-1}M_G
\cong
\Hom_{\mathcal H^{-1}\FF_G}
\left(
\bigwedge\nolimits^4(\mathcal H^{-1}E),
\mathcal H^{-1}\FF_G
\right).
\]
The exterior product of the images of $x_i,y_i,x_j,y_j$ in
$\mathcal H^{-1}E$ has degree $(0,2\mathbf e_i+2\mathbf e_j)$,
and its dual basis element has the opposite degree.
After further localization at $\aa_G\mathcal H^{-1}\RR_G$,
this isomorphism agrees with \eqref{eq:multipartite-local-ext}
for $\pp=(0)$, since both arise from the Koszul resolution
on the same ordered regular sequence $x_i,y_i,x_j,y_j$.
Thus $\lambda_{ij}\in\mathcal H^{-1}M_G$ is homogeneous of degree
$(0,-2\mathbf e_i-2\mathbf e_j)$. Since
$\deg f_{ij}^2=(2,2\mathbf e_i+2\mathbf e_j)$, we obtain
$\deg\eta=(2,\mathbf0)$.

Since $f_{ij}^2\in\mathcal A_2$, we have
$D_G\subseteq f_{ij}^{-2}\FF_G\subseteq\mathcal H^{-1}\FF_G$.
For each nonzero homogeneous $a\in D_G$, the dual grading gives
$\deg(af_{ij}^2)=\deg a+\deg f_{ij}^2$, so the inclusion
$D_G\subseteq\mathcal H^{-1}\FF_G$ preserves degrees.
The equality $M_G=D_G\eta$ from Step~2 therefore yields the graded
isomorphism
\[
D_G(-2)\xrightarrow{\sim}M_G,\qquad a\longmapsto a\eta.
\]
In particular, $\indeg M_G=2+\indeg D_G$.
\end{proof}

\section{Depth Stabilization and Critical Betti Numbers}
\label{sec:depth-betti}
\label{sec6}

For $r\ge3$, Theorem~\ref{thm:multipartite-reflexive-ideal}
gives the graded isomorphism $M_G\cong D_G(-2)$ and shows that
$\depth J_G^t$ stabilizes at its critical depth $4$.
We compute the multigraded components of $D_G$ to determine
the critical-depth stabilization threshold $\tau(J_G)$ and
the critical multigraded and total Betti numbers of each power $J_G^t$.
Combining these Betti number formulas with known depth results,
we determine the complete depth function $t\mapsto\depth J_G^t$.

\subsection{Graded components and the stabilization threshold}
Recall that
$D_G=(\FF_G:_K\mathcal A_2\FF_G)
=\{a\in K\mid a\mathcal A_2\subseteq\FF_G\}$
and that $V_1,\ldots,V_s$ are the nonsingleton parts of $G$.

\begin{proposition}
	\label{prop:DG-colon-components}
	Assume $r\ge3$. Then $D_G\subseteq\FF_G$. Moreover, for any $d\ge0$
	and $\boldsymbol\alpha\in\mathbb Z^N$,
	\[
	(D_G)_{d,\boldsymbol\alpha}=
	\begin{cases}
		\mathcal A_{d,\boldsymbol\alpha},
		&\begin{gathered}
			c_k(\boldsymbol\alpha)\le d-2\quad(1\le k\le s),\\
			c_k(\boldsymbol\alpha)\le d\quad(s<k\le r),
		\end{gathered}\\[1mm]
		0,&\text{otherwise}.
	\end{cases}
	\]
\end{proposition}

\begin{proof}
	Let $\mathfrak n=(f_{ij}\mid \{i,j\}\in E(G))$ be the homogeneous
	maximal ideal of $\FF_G$, and let $\pp$ be a height-one prime of
	$\FF_G$. Since $\FF_G$ is standard graded,
	$\htop_{\FF_G}\mathfrak n=\dim\FF_G$.
	By Proposition~\ref{prop:multipartite-fiber-structure}\textup{(2)},
	this common value is $2N-3\ge 2r-3>1$.
	Thus we can choose an edge $\{i,j\}\in E(G)$ with $f_{ij}\notin\pp$.
	For any $a\in D_G$, we have $af_{ij}^2\in\FF_G$ since
	$f_{ij}^2\in\mathcal A_2$. As $f_{ij}$ is a unit in $(\FF_G)_{\pp}$,
	it follows that $a\in(\FF_G)_{\pp}$. The ring $\FF_G$ is normal by
	Lemma~\ref{lem:multipartite-CM-input}. Since $\pp$ was arbitrary,
	Lemma~\ref{lem:reflexive-height-one}\textup{(2)} applied to $\FF_G$
	gives
	\[
	D_G\subseteq
	\bigcap_{\htop_{\FF_G}\pp=1}(\FF_G)_{\pp}
	=\FF_G.
	\]
	
	The inclusions $D_G\subseteq\FF_G\subseteq\mathcal A$ preserve degrees.
	Fix $d\ge0$ and $\boldsymbol\alpha\in\mathbb Z^N$, and let
	$0\ne b\in\mathcal A_{d,\boldsymbol\alpha}$. Since $\mathcal A_2$
	is spanned over $\kk$ by products of two minors, $b\in D_G$ if and
	only if
	\[
	\tag{$\S\S$}\label{condition}
	bf_{uv}f_{wz}\in\FF_G
	\quad\text{for all }1\le u<v\le N\text{ and }1\le w<z\le N.
	\]
	
	The product $f_{uv}f_{wz}$ has multidegree
	$\mathbf e_u+\mathbf e_v+\mathbf e_w+\mathbf e_z$, and
	\[
	c_k(\mathbf e_u+\mathbf e_v+\mathbf e_w+\mathbf e_z)
	=|\{u,v\}\cap V_k|+|\{w,z\}\cap V_k|.
	\]
	Let $m_k$ be the maximum of this value over all such products.
	Each intersection has size at most $\min\{2,|V_k|\}$.
	Both attain this size for a square $f_{uv}^2$ by choosing
	two distinct vertices of $V_k$ if $|V_k|\ge2$, and its sole
	vertex together with another vertex if $|V_k|=1$. Thus
	\[
	m_k=2\min\{2,|V_k|\}=
	\begin{cases}
		4,&1\le k\le s,\\
		2,&s<k\le r.
	\end{cases}
	\]
	
	Each $bf_{uv}f_{wz}$ is nonzero because $\mathcal A$ is a domain.
	These products have Rees degree $d+2$, and by additivity of $c_k$,
	the maximum value of $c_k$ on their multidegrees is
	$c_k(\boldsymbol\alpha)+m_k$. By
	Proposition~\ref{prop:partitioned-plucker-components},
	\eqref{condition} is therefore equivalent to
	\[
	c_k(\boldsymbol\alpha)+m_k\le d+2
	\quad\text{for all }1\le k\le r.
	\]
	Substituting the values of $m_k$ gives the two bounds in the statement.
\end{proof}

\medskip
For $r\ge3$, set
\[
\theta(G):=
\begin{cases}
2,&\text{if } s=0,\\[1mm]
2+\displaystyle\max\left\{2,
\left\lceil\dfrac{2s}{r-2}\right\rceil\right\},& \text{if } s\ge1.
\end{cases}
\]
We next show that $\theta(G)$ is precisely the threshold for the nonzero Rees degrees of the critical module $M_G$.

\begin{proposition}
\label{prop:multipartite-critical-degrees}
Assume $r\ge3$. For any $t\ge1$, $(M_G)_t\ne0$ if and only if $t\ge\theta(G)$.
\end{proposition}

\begin{proof}
	Set $d=t-2$. By Theorem~\ref{thm:multipartite-reflexive-ideal},
	$(M_G)_t\cong(D_G)_d$.
	
	If $s=0$, then $G=K_N$ and $\FF_G=\mathcal A$. The definition of
	$D_G$ gives $\mathcal A\subseteq D_G$, and
	Proposition~\ref{prop:DG-colon-components} gives $D_G\subseteq\FF_G$.
	Thus $D_G=\mathcal A$. Since $\mathcal A$ is nonnegatively graded
	and $f_{12}^d$ is a nonzero element of $\mathcal A_d$ for every
	$d\ge0$, we have $(M_G)_t\ne0$ if and only if $t\ge2=\theta(G)$.
	
	Now assume that $s\ge1$, and set
	\[
	u_k=
	\begin{cases}
		d-2,&\text{if }1\le k\le s,\\
		d,&\text{if }s<k\le r.
	\end{cases}
	\]
	Suppose that $(D_G)_d\ne0$. By the graded inclusion
	$D_G\subseteq\mathcal A$, we have $d\ge0$ and there exists
	$\boldsymbol\alpha\in\mathbb Z_{\ge0}^N$ such that
	$(D_G)_{d,\boldsymbol\alpha}\ne0$ and $|\boldsymbol\alpha|=2d$.
	Proposition~\ref{prop:DG-colon-components} gives
	$0\le c_k(\boldsymbol\alpha)\le u_k$ for every $k$.
	Taking $k=1$ gives $d\ge2$. Summing over all parts gives
	\[
	2d=\sum_{k=1}^r c_k(\boldsymbol\alpha)
	\le\sum_{k=1}^r u_k=rd-2s.
	\]
	Hence $(r-2)d\ge2s$.
	
	Conversely, suppose that $d\ge2$ and $(r-2)d\ge2s$. Then
	$0\le u_k\le d$ for every $k$ and $\sum_{k=1}^r u_k\ge2d$.
	Choose $w_k\in V_k$ for each $k$, and form a list by writing
	$u_1$ copies of $w_1$, followed by $u_2$ copies of $w_2$, and so on.
	Let $v_1,\ldots,v_{2d}$ be the first $2d$ entries of this list.
	Since each block has length at most $d$, the vertices $v_i$ and
	$v_{i+d}$ lie in distinct parts for each $1\le i\le d$.
	
	Set $\boldsymbol\beta=\sum_{j=1}^{2d}\mathbf e_{v_j}$. The product
	$\prod_{i=1}^d f_{v_i,v_{i+d}}$ is a nonzero element of
	$\mathcal A_{d,\boldsymbol\beta}$. Since
	$c_k(\boldsymbol\beta)\le u_k$ for every $k$,
	Proposition~\ref{prop:DG-colon-components} gives that this product
	belongs to $(D_G)_{d,\boldsymbol\beta}$. Thus $(D_G)_d\ne0$.
	
	We have shown that $(D_G)_d\ne0$ if and only if $d\ge2$ and
	$(r-2)d\ge2s$. By the definition of $\theta(G)$ and the equality
	$d=t-2$, these inequalities are equivalent to $t\ge\theta(G)$.
\end{proof}

\begin{theorem}
\label{thm:multipartite-threshold}
Assume $r\ge3$. For any $t\ge1$, $\depth J_G^t=4$ if and only if $t\ge\theta(G)$.
Consequently,
\[
\dstab(J_G)=\tau(J_G)=\sigma(J_G)=\theta(G).
\]
\end{theorem}

\begin{proof}
	By Proposition~\ref{prop:multipartite-fiber-structure}\textup{(3)},
	the critical depth of the ordinary power family of $J_G$ is $4$.
	Corollary~\ref{cor:critical-depth} and
	Proposition~\ref{prop:multipartite-critical-degrees} give
	\[
	\depth J_G^t=4
	\quad\Longleftrightarrow\quad (M_G)_t\ne0
	\quad\Longleftrightarrow\quad t\ge\theta(G).
	\]
	Thus the depth first attains $4$ at $t=\theta(G)$ and stays at $4$
	thereafter. The definitions of $\dstab(J_G)$, $\tau(J_G)$, and
	$\sigma(J_G)$ give the asserted equalities.
\end{proof}

\begin{corollary} \label{cor:multipartite-uniform-bound}
Assume $r\ge3$. Then
\[
\dstab(J_G)=\theta(G)=
\begin{cases}
2,&s=0,\\
4,&1\le s\le r-2,\\
5,&s=r-1,\ r\ge4,\ \text{or }s=r,\ r\ge6,\\
6,&(r,s)\in\{(3,2),(4,4),(5,5)\},\\
8,&(r,s)=(3,3).
\end{cases}
\]
In particular, $\dstab(J_G)$ depends only on $r$ and $s$.
\end{corollary}

\begin{proof}
By Theorem \ref{thm:multipartite-threshold}, it suffices to evaluate $\theta(G)$. The case $s=0$ is immediate. For $s\ge1$, put $a=r-s$. Then $2s/(r-2)=2+(4-2a)/(r-2)$. If $a\ge2$, then $\theta(G)=4$; if $a=1$, then $\theta(G)=6$ for $r=3$ and $\theta(G)=5$ for $r\ge4$. If $a=0$, then $\theta(G)=8$ for $r=3$, $\theta(G)=6$ for $r=4,5$, and $\theta(G)=5$ for $r\ge6$.
\end{proof}

\subsection{The critical Betti numbers}

For $d\ge0$, set
\[
\mathcal C_d(G):=
\left\{\boldsymbol\alpha\in\mathbb Z_{\ge0}^N \,\middle|\,
\begin{gathered}
	|\boldsymbol\alpha|=2d,\\
	c_k(\boldsymbol\alpha)\le d-2\quad(1\le k\le s),\\
	c_k(\boldsymbol\alpha)\le d\quad(s<k\le r)
\end{gathered}
\right\}.
\]
For a polynomial $P$ and a monomial $m$, write $[m]P$ for the
coefficient of $m$ in $P$.

\begin{corollary}\label{cor:multipartite-critical-betti-row}
	Assume $r\ge3$ and set $\boldsymbol\omega=2\sum_{i=1}^N\mathbf e_i$.
	For $t\ge2$ and $\boldsymbol\gamma\in\mathbb Z^N$, put
	$\boldsymbol\alpha=\boldsymbol\gamma-\boldsymbol\omega$. Then
	\[
	\beta_{2N-4,\boldsymbol\gamma}(J_G^t)
	=\begin{cases}
		\displaystyle [z^{t-2}]
		\left((1-z)\prod_{i=1}^N\left(\sum_{j=0}^{\alpha_i}z^j\right)\right),
		&\text{if }\boldsymbol\alpha\in\mathcal C_{t-2}(G),\\[1mm]
		0,&\text{otherwise}.
	\end{cases}
	\]
	Moreover, for $t\ge2$,
	\[
	\begin{aligned}
		\beta_{2N-4}(J_G^t)
		&=\beta_{2N-4,\,2N+2t-4}(J_G^t)\\
		&=\sum_{\boldsymbol\alpha\in\mathcal C_{t-2}(G)}
		[z^{t-2}]
		\left((1-z)\prod_{i=1}^N\left(\sum_{j=0}^{\alpha_i}z^j\right)\right).
	\end{aligned}
	\]
	For $1\le t<\theta(G)$, all critical Betti numbers of $J_G^t$
	vanish. For $t\ge\theta(G)$, the critical Betti numbers of $J_G^t$
	are its top Betti numbers.
\end{corollary}

\begin{proof}
For $t\ge2$ and $\boldsymbol\gamma\in\mathbb Z^N$,
Corollary~\ref{cor:critical-betti-row} and
Theorem~\ref{thm:multipartite-reflexive-ideal} give
\[
\beta_{2N-4,\boldsymbol\gamma}(J_G^t)
=\dim_{\kk}(M_G)_{t,\boldsymbol\alpha}
=\dim_{\kk}(D_G)_{t-2,\boldsymbol\alpha}.
\]
Since $\mathcal A_{t-2}$ is supported in nonnegative multidegrees
of total degree $2(t-2)$,
Proposition~\ref{prop:DG-colon-components} shows that this dimension
equals $\dim_{\kk}\mathcal A_{t-2,\boldsymbol\alpha}$ for
$\boldsymbol\alpha\in\mathcal C_{t-2}(G)$ and is zero otherwise.
When $t=2$ and $\boldsymbol\alpha\in\mathcal C_0(G)$, we have
$\boldsymbol\alpha=\mathbf 0$. Since $\mathcal A_{0,\mathbf 0}=\kk$,
the formula follows by taking the constant term of $1-z$.

Now suppose that $t\ge3$ and
$\boldsymbol\alpha\in\mathcal C_{t-2}(G)$.  Let $X_1,\ldots,X_N$ be auxiliary variables over $\mathbb Z$, and write $X^{\boldsymbol\alpha} =X_1^{\alpha_1}\cdots X_N^{\alpha_N}$. By the standard monomial theory for the Pl\"ucker algebra \cite[Section 2.1]{Speyer2026} (see also \cite[Theorem (4.3)]{BrunsVetterDeterminantal}), the semistandard Pl\"ucker monomials of Rees degree $t-2$ form a basis of $\mathcal A_{t-2}$ and are indexed by semistandard Young tableaux of shape $(t-2,t-2)$, with their multidegrees equal to the tableau contents. Consequently,
\[
\sum_{\boldsymbol\alpha\in\mathbb Z_{\ge0}^N}\dim_{\kk}\mathcal A_{t-2,\boldsymbol\alpha}X^{\boldsymbol\alpha}=s_{(t-2,t-2)}(X_1,\ldots,X_N),
\]
where $s_{(t-2,t-2)}$ is the Schur polynomial.

For all $j\ge0$, let
$H_j=\sum_{|\boldsymbol\beta|=j}X^{\boldsymbol\beta}$
denote the complete homogeneous symmetric polynomial of degree $j$ in $X_1,\ldots,X_N$, where $\boldsymbol\beta$ ranges over $\mathbb Z_{\ge0}^N$. According to \cite[Chapter~I, (3.4)]{MacdonaldSymmetric}, one has
\[
s_{(t-2,t-2)}=H_{t-2}^2-H_{t-1}H_{t-3}.
\]
For $|\boldsymbol\alpha|=2(t-2)$ and $0\le a\le2(t-2)$, expanding the definitions of $H_a$ and $H_{2(t-2)-a}$, one has
\[
[X^{\boldsymbol\alpha}]
(H_aH_{2(t-2)-a})
=\#\left\{
\boldsymbol\beta\in\mathbb Z_{\ge0}^N:
\boldsymbol\beta\le\boldsymbol\alpha,\
|\boldsymbol\beta|=a
\right\}
=[z^a]\prod_{i=1}^N
\left(\sum_{j=0}^{\alpha_i}z^j\right).
\]
Taking $a=t-2$ and $a=t-3$ in the preceding coefficient formula, we obtain
\[
\dim_{\kk}\mathcal A_{t-2,\boldsymbol\alpha}
=[X^{\boldsymbol\alpha}]
(H_{t-2}^2-H_{t-3}H_{t-1})
=[z^{t-2}](1-z)
\prod_{i=1}^N
\left(\sum_{j=0}^{\alpha_i}z^j\right).
\]

For $t\ge2$, if $\beta_{2N-4,\boldsymbol\gamma}(J_G^t)\ne0$,
then $\boldsymbol\alpha\in\mathcal C_{t-2}(G)$, so the standard
degree is
\[
|\boldsymbol\gamma|
=|\boldsymbol\alpha|+|\boldsymbol\omega|
=2(t-2)+2N=2N+2t-4.
\]
Summing over $\boldsymbol\alpha\in\mathcal C_{t-2}(G)$ therefore
gives both $\beta_{2N-4}(J_G^t)$ and
$\beta_{2N-4,\,2N+2t-4}(J_G^t)$.

For $t\ge1$, Proposition~\ref{prop:multipartite-critical-degrees}
gives $(M_G)_t\ne0$ exactly when $t\ge\theta(G)$.
The asserted vanishing and the identification with the top Betti
numbers then follow from Corollary~\ref{cor:critical-betti-row}.
\end{proof}

\subsection{The depth function}

By Theorem~\ref{thm:multipartite-threshold}, it remains to determine
$\depth J_G^t$ for $1\le t<\theta(G)$.

\begin{proposition}\label{prop:multipartite-prestable-depth}
Assume $r\ge3$ and $s\ge1$. Recall that $n_s=|V_s|$ is the
minimum size among the nonsingleton parts of $G$.
For any $1\le t<\theta(G)$,
\[
\depth J_G^t=
\begin{cases}
n_s+3,&\text{if } t=1\text{ or }s=1,\\
5,&\text{if } s\ge2\text{ and }t\ge2.
\end{cases}
\]
\end{proposition}

\begin{proof}
Suppose first that $s=1$. Then $\theta(G)=4$. After relabeling the
vertices, we may assume that $\overline{V_1}=[r-1]$. By
\eqref{eq:multipartite-power-decomposition},
\[
J_G^t=J_{K_N}^t\cap P_{[r-1]}^t.
\]
Since $N-(r-1)=n_1\ge2$, \cite[Lemma~4.3]{WangTangJiangTripartite}
gives $\depth(S/J_G^t)=n_1+2$ for $t=1,2,3$. Hence
$\depth J_G^t=n_1+3$. Assume now that $s\ge2$. For $t=1$, we have $\depth(S/J_G)=n_s+2$
by \cite[Corollary~4.5]{KumarSarkarDepth} if $r=s$ and by
\cite[Lemma~2.10]{WangTangJiangTripartite} if $r>s$.
Hence $\depth J_G=n_s+3$.

Suppose that $2\le t<\theta(G)$. By
Theorem~\ref{thm:multipartite-threshold}, $\depth J_G^t$ is
strictly greater than the minimum depth $4$. Thus
$\depth J_G^t\ge5$, and it suffices to prove that
$\depth J_G^t\le5$.

Let $G_1$ and $G_2$ be the complete multipartite graphs on $[N]$
whose nonsingleton parts are $V_1$ and $V_2,\ldots,V_s$,
respectively. Clearly, both graphs have at least $r\ge3$ parts.
By \eqref{eq:multipartite-power-decomposition},
\[
J_{G_1}^t=J_{K_N}^t\cap P_{\overline{V_1}}^t
\quad\text{and}\quad
J_{G_2}^t=J_{K_N}^t\cap
\left(\bigcap_{a=2}^s P_{\overline{V_a}}^t\right).
\]
Thus $J_{G_1}^t\cap J_{G_2}^t=J_G^t$. Since
$\overline{V_1}\cup\overline{V_a}=[N]$ for $2\le a\le s$,
\cite[Lemma~2.8(1)]{WangTangJiangTripartite} gives
$J_{G_1}^t+J_{G_2}^t=J_{K_N}^t$. Hence we obtain the
$\mathbb Z^N$-graded short exact sequence
\[
0\longrightarrow J_G^t
\longrightarrow J_{G_1}^t\oplus J_{G_2}^t
\longrightarrow J_{K_N}^t\longrightarrow0.
\]

Choose $u\in V_1$ and $v\in V_2$, and set
\[
\boldsymbol\alpha=(t-2)(\mathbf e_u+\mathbf e_v),\qquad
\boldsymbol\omega=2\sum_{i=1}^N\mathbf e_i,\qquad
\boldsymbol\gamma=\boldsymbol\omega+\boldsymbol\alpha.
\]
Since all parts of $K_N$ are singletons,
$\boldsymbol\alpha\in\mathcal C_{t-2}(K_N)$. By
Corollary~\ref{cor:multipartite-critical-betti-row},
\[
\beta_{2N-4,\boldsymbol\gamma}(J_{K_N}^t)
=[z^{t-2}]\left((1-z)(1+z+\cdots+z^{t-2})^2\right)=1.
\]
For $i=1,2$, $V_i$ is a nonsingleton part of $G_i$, and
$\sum_{j\in V_i}\alpha_j=t-2>t-4$. Hence
$\boldsymbol\alpha\notin\mathcal C_{t-2}(G_i)$, and the same
corollary gives
\[
\beta_{2N-4,\boldsymbol\gamma}(J_{G_1}^t)
=\beta_{2N-4,\boldsymbol\gamma}(J_{G_2}^t)=0.
\]

Thus the long exact sequence of $\Tor$ associated with the
preceding short exact sequence gives an injection in multidegree
$\boldsymbol\gamma$
\[
\Tor_{2N-4}^S(J_{K_N}^t,\kk)_{\boldsymbol\gamma}
\hookrightarrow
\Tor_{2N-5}^S(J_G^t,\kk)_{\boldsymbol\gamma}.
\]
Since the source is nonzero, $\pd_S J_G^t\ge2N-5$.
By the Auslander--Buchsbaum formula, $\depth J_G^t\le5$.
\end{proof}

\begin{theorem} \label{thm:multipartite-depth-function}
Assume $r\ge3$. For every $t\ge1$,
\[
\depth J_G^t=
\begin{cases}
N+2,&\text{if }s=0,\ t=1,\\
n_1+3,&\text{if }s=1,\ t<\theta(G),\\
n_s+3,&\text{if }s\ge2,\ t=1,\\
5,&\text{if }s\ge2,\ 2\le t<\theta(G),\\
4,&\text{if }t\ge\theta(G).
\end{cases}
\]
\end{theorem}

\begin{proof}
For $t\ge\theta(G)$, the formula follows from
Theorem~\ref{thm:multipartite-threshold}. For $s\ge1$ and
$1\le t<\theta(G)$, it follows from
Proposition~\ref{prop:multipartite-prestable-depth}.
Since $\theta(G)=2$ when $s=0$, it remains to consider
$s=0$ and $t=1$.

In this case, $G=K_N$, so $J_G$ is the ideal of maximal minors of
a generic $2\times N$ matrix. By
\cite[Theorem~(2.5) and Corollary~(2.8)]{BrunsVetterDeterminantal},
$S/J_G$ is Cohen--Macaulay of dimension $N+1$. Hence
$\depth J_G=\depth(S/J_G)+1=N+2$.
\end{proof}

\begin{remark}
For a complete bipartite graph $G$ on at least three vertices,
the depth of $J_G$ follows from
\cite[Theorem~3.9 and Corollary~4.5]{KumarSarkarDepth}, and the
depth of $J_G^t$ for $t\ge2$ follows from \cite{WangTangBipartite}.
For $G=K_{1,1}$, every power of $J_G$ is principal and has depth $4$.
Together with Theorem~\ref{thm:multipartite-depth-function}, these
results determine the depth function $t\mapsto\depth J_G^t$ for
every complete multipartite graph $G$ with at least one edge.
\end{remark}

\section*{Statements and Declarations}


\subsection*{\bf Funding}\ \\[-0.3cm]

\noindent This research was supported by the National Natural Science Foundation of China (Grant No. 11971338) for the second
author and the Natural Science Research of the Jiangsu Higher Education Institutions of China (Grant No. 25KJB110015) for the third author.

\subsection*{\bf Ethical approval}\ \\[-0.3cm]

\noindent Not applicable.


\subsection*{\bf Competing interests}\ \\[-0.3cm]

\noindent The authors declare that there are no conflict of interests.


\subsection*{\bf Availability of data and materials}\ \\[-0.3cm]

\noindent Data sharing not applicable to this work as no data sets were generated or analysed during the current study.

\subsection*{\bf Declaration on the use of generative AI}\ \\[-0.3cm]

\noindent  The main ideas and proof strategies of this paper were developed by the authors. Based on the authors' initial draft, ChatGPT and DeepSeek were used to assist in checking, correcting, and refining mathematical arguments, searching for relevant literature, and polishing the exposition. All AI-assisted revisions were independently verified by the authors, who take full responsibility for the content of the paper.

\end{document}